\documentclass[journal]{IEEEtran}
\usepackage{amsthm}

\usepackage{amsmath}
\usepackage{amssymb}
\usepackage{xcolor}
\usepackage{graphicx}
\usepackage{subcaption}

\usepackage{hyperref}
\hypersetup{colorlinks=true, 
linkcolor=blue, 
filecolor=magenta, 
urlcolor=cyan}
\usepackage{algorithm}
\usepackage{algpseudocode}

\newtheorem{theorem}{Theorem}[section]
\newtheorem{lemma}[theorem]{Lemma}
\newtheorem{corollary}[theorem]{Corollary}
\newtheorem{proposition}[theorem]{Proposition}
\newtheorem{assumption}[theorem]{Assumption}
\newtheorem{definition}[theorem]{Definition}
\newtheorem{remark}{Remark}[section]
\newtheorem{example}{Example}[section]
\newtheorem{problem}{Problem}

\let\epsilon\varepsilon
\newcommand{\real}{\mathbb{R}}
\newcommand{\sphere}{\mathbb{S}}
\newcommand{\integernonnegative}{\mathbb{Z}_{\geq 0}}
\newcommand{\PP}{\mathcal{P}}
\newcommand{\NN}{\mathcal{N}}
\newcommand{\MM}{\mathcal{M}}
\newcommand{\WW}{\mathcal{W}}
\newcommand{\subscr}[2]{#1_{\textup{#2}}}
\newcommand{\supscr}[2]{#1^{\textup{#2}}}
\newcommand{\until}[1]{\{1,\ldots,#1\}}
\newcommand{\setdef}[2]{\{#1\mid\nobreak #2\}}
\newcommand{\Bigsetdef}[2]{\Bigl\{#1\,\Bigm|\,#2\Bigr\}}
\DeclareMathOperator{\rank}{rank}
\DeclareMathOperator*{\argmin}{arg\,min}
\DeclareMathOperator{\spanop}{span}
\newcommand{\spn}[1]{\spanop #1}
\newcommand{\interior}[1]{\operatorname{int}(#1)}
\newcommand{\diag}[1]{\operatorname{diag}(#1)}

\newcommand{\ZZ}{\mathcal{Z}}
\newcommand{\CC}{\mathcal{C}}
\renewcommand{\SS}{\mathcal{S}}

\newcommand{\SSpsd}{\SS_{\succeq 0}}
\newcommand{\SSnsd}{\SS_{\preceq 0}}
\newcommand{\symmatrices}[1]{\sphere^{#1}}
\newcommand{\symmatrixpdf}[1]{\sphere_{\succ 0}^{#1}}
\newcommand{\symmatrixpsdf}[1]{\sphere_{\succeq 0}^{#1}}
\newcommand{\symmatrixnsdf}[1]{\sphere_{\preceq 0}^{#1}}

\newcommand{\activeset}{\mathcal{I}_0}
\newcommand{\violateset}{\mathcal{I}_{\ge 0}}

\newcommand{\tangentcone}[2]{\mathcal{T}\bigl(#1,#2\bigr)}
\newcommand{\pseutancone}[2]{\subscr{\mathcal{T}}{ps}\bigl(#1,#2\bigr)}
\newcommand{\criticalcone}{\mathcal{CR}}
\newcommand{\linearcone}{\mathcal{LC}}
\newcommand{\multcone}{\mathcal{MC}}

\newcommand{\tr}{\operatorname{tr}}
\newcommand{\eig}{\operatorname{eig}}

\newcommand{\aff}{\operatorname{aff}}
\newcommand{\app}{\mathcal{OA}}
\newcommand{\linearspace}{\operatorname{lin}}

\newcommand{\Cov}{\operatorname{Cov}}
\newcommand{\Prob}{\mathbb{P}}

\newcommand{\Image}{\operatorname{Im}}

\newcommand{\diff}{\mathrm{d}}
\newcommand{\Lie}{\mathrm{L}}

\newcommand{\zstar}{z^\star}
\newcommand{\Lambdastar}{\Lambda^\star}

\newcommand{\bulletsym}{\hbox{$\bullet$}}
\newcommand{\bulletend}{\relax\ifmmode\else\unskip\hfill\fi\bulletsym}

\makeatletter
\newcommand{\longthmtitle}[1]{%
  \mbox{}%
  \@ifpackageloaded{amsthm}{%
    \emph{(#1)\the\thm@headpunct}%
  }{%
    \emph{(#1):}%
  }%
}
\makeatother

\newcommand{\oprocendsymbol}{\hbox{$\bullet$}} %
\newcommand{\oprocend}{\relax\ifmmode\else\unskip\hfill\fi\oprocendsymbol}

\newcommand{\proofend}{%
  \ifdefined\qed
    \qed
  \else
    \unskip\nobreak\hfill
    \ifdefined\QED
      \QED
    \else
      \IEEEQED
    \fi
  \fi
}

\title{\LARGE\bf Safe Gradient Flows for Mean--Covariance Optimization}

\author{Xuting Gao \quad Jorge Cort{\'e}s \quad Sonia Mart{\'\i}nez
    \thanks{The authors are with the Department of Mechanical and
    Aerospace Engineering at the University of California, San Diego,
    CA, USA. (e-mail: \{xug003, jocortes, soniamd\}@ucsd.edu).}}

\begin{document}

\maketitle

\begin{abstract}
  This paper studies stochastic programs whose objective and
  constraints admit exact or approximate representations in terms of
  the mean and covariance of distributions with finite, second-order
  moments. %
  We develop safe gradient flows to solve these problems that
  minimally modify the objective gradient direction while rendering
  the constraints feasible and forward invariant. To do this, we first
  obtain directly applicable first-order optimality conditions in
  terms of a matrix Mangasarian--Fromovitz constraint
  qualification. Then, we show how the pointwise conic program that
  defines a multiplier-based flow is strictly feasible and admits a
  unique optimal velocity. After this, we show how the multiplier
  formulation is equivalent to a velocity flow version, the
  mean-covariance safe gradient flow, and establish its stability
  properties (asymptotic, and exponential, respectively) under
  appropriate regularity conditions.
  In connection with stochastic control problems, we characterize
  affine stochastic differential equations that exactly realize the
  prescribed mean-covariance trajectories without requiring the
  underlying distributions to be Gaussian. This characterization
  includes a minimum-energy realization and a compatibility condition
  for singular covariance matrices. Numerical examples, including a
  motion planning problem for a very large swarm, illustrate the
  safety, convergence, and performance of the proposed approach.
\end{abstract}

\section{Introduction}
\label{sec:intro}

Stochastic optimization finds applications in multiple areas such as
stochastic control~\cite{JP-PT:24}, estimation~\cite{CC-SB:24},
planning under uncertainty~\cite{OG-LF-DG-JA:25}, and mean-field
control~\cite{MZ-SO-WL:25}.  These problems generally involve
expectations, probabilistic constraints, or directly employ
probability distributions as decision variables.  Such optimizations
over probability measures lead to infinite-dimensional problems which
are intractable in principle. Thus, a widely used alternative relies
on problem reduction via distributional moments. In particular, mean and
covariance often provide either an exact representation of the
objective and constraints or the basis for a tractable approximation.
The resulting programs frequently involve matrix-valued constraints,
including covariance admissibility, ambiguity-set descriptions, or
safety-critical specifications.  Motivated by this, we study
conditions under which safe gradient flows define well-posed and
stable optimization dynamics that can make matrix-valued
constraints in mean--covariance spaces forward invariant.

In stochastic control, covariance control initially addressed the
assignment of stationary state covariances through linear feedback and
the minimization of control effort \cite{AH-RES:87,KMG-RES:97}.
Subsequent developments %
considered prescribed endpoint distributions or moments
\cite{YC-TTG-MP:15,KO-MG-PT:18,YC-TTG-MP:18}, with applications to
stochastic motion planning, chance-constrained control, and optimal
transport \cite{YC-TTG-MP:21}. Complementary to these efforts, in this
work we seek mean and covariance values that solve a constrained
stochastic optimization problem, without prescribing a target
distribution or assuming a particular distributional family.

A dynamic systems viewpoint on optimization facilitates the analysis
and design of optimization algorithms~\cite{AH-ZH-SB-GH-FD:24}.
Existing continuous-time approaches to constrained optimization
include projected dynamical systems~\cite{AH-SB-FD:21}, primal--dual
and saddle-point dynamics~\cite{AC-BG-JC:17-sicon}, and nonsmooth
dynamical systems~\cite{MM-MIJ:22}. Here, we focus on the preservation
of multiple nonlinear matrix inequalities along continuous-time
optimization dynamics in mean-covariance spaces.
 
The recent safe gradient flow framework~\cite{AA-JC:24-tac} interprets
the feasible set as a safe set and modifies the nominal negative
gradient through control barrier functions. The resulting dynamics
possess an anytime property: a trajectory initialized in the feasible
set remains feasible even if the optimization is terminated before
convergence.  Their relation with projected dynamics and continuous
CBF-based approximations has been further studied in
\cite{GD-JC-WPMHH:25}.  As they do not require projection, these
algorithms may show faster convergence, which has been further
leveraged in the design of accelerated methods~\cite{XG-SM:26-cssl}.
More recently, matrix control barrier functions have extended the
barrier-function approach from scalar constraints to safe sets
described directly by matrix inequalities \cite{PO-YX-RMB-JF-ADA:25}.
This framework makes it possible to impose semidefinite safety
conditions without replacing them by potentially nonsmooth
extremal-eigenvalue constraints.

Combining safe gradient flows with matrix-valued constraints raises
several questions that do not arise in the scalar setting. The order
relation is induced by the positive-semidefinite cone, and the
associated Lagrange multipliers are themselves positive-semidefinite
matrices. Consequently, constraint activation and complementarity must
be characterized through the null spaces and spectral decompositions
of the constraint matrices. Moreover, the flow velocity is defined by
a parameterized strongly convex conic program, and its feasibility and
local regularity depend on constraint qualifications and sensitivity
properties from nonlinear semidefinite programming
\cite{JFB-AS:13,DS:06-mor}. Relating the equilibria of the flow to
solutions of the original program further requires an appropriate
matrix-valued multiplier rule \cite{MG:69,SMR:76}.

To address these challenges, we consider stochastic programs whose
objectives and constraints admit exact or approximate mean--covariance
representations. The resulting problem contains multiple, possibly
nonlinear, matrix-valued inequalities of potentially different
dimensions. At each point, we define the Mean-Covariance Safe
Gradient Flow (MC-SGF) by selecting the velocity closest to the
nominal negative gradient among those satisfying the matrix barrier
conditions. This construction preserves the original conic structure
and avoids scalarization through individual eigenvalue inequalities.

Our analysis first establishes the optimality conditions needed to
interpret the equilibria of the flow. Specifically, we specialize
Guignard's abstract multiplier rule to finite-dimensional products of
symmetric-matrix spaces and identify a specific matrix
Mangasarian--Fromovitz constraint qualification that guarantees the
existence and boundedness of matrix-KKT multipliers. We then establish
strict feasibility of the pointwise conic program and the equivalence
between its velocity and multiplier formulations. These results allow
us to characterize feasible equilibria as KKT points and to study
forward invariance and local convergence of the MC-SGF. In particular,
we identify matrix constraint qualification conditions that guarantee
the local Lipschitzness (resp.~differentiability) of the flow as well
as its local asymptotic (resp.~exponential) convergence. Finally, we
characterize the affine stochastic differential equations that exactly
realize the prescribed mean--covariance trajectories. Since this
realization only uses the first two moments, it also applies to
non-Gaussian initial distributions.

A preliminary conference version of this work appeared
in~\cite{XG-JC-SM:26-cdc}. The present manuscript substantially
extends that work in both scope and analysis. First, whereas
\cite{XG-JC-SM:26-cdc} focused on Gaussian steering, the formulation
here applies to arbitrary distributions with finite second moments
whose stochastic programs admit exact or approximate mean--covariance
representations. Second, we develop explicit optimality conditions and
constraint qualifications for programs with multiple nonlinear
matrix-valued inequalities. Third, we provide complete proofs of the
feasibility and equivalence of the safe gradient flow constructions
while strengthening the convergence analysis to include possibly
infeasible initial conditions and local exponential
stability. Finally, we give a complete characterization of the affine
stochastic realizations of the moment flow, including a minimum-energy
realization and necessary and sufficient realizability conditions at
singular covariance matrices.  The simulations section is also
expanded with a large swarm motion planning example. 

\emph{Notation:} Let $\real$ denote the set of real numbers,
$\symmatrices{n}$ the set of real symmetric $n\times n$ matrices, and
$\symmatrixpdf{n}$ (resp.~$\symmatrixpsdf{n}$) the set of symmetric
positive definite (resp.~positive semidefinite) $n\times n$
matrices. The notation $A\succ 0$ (resp.~$A\succeq 0$) means that
$A\in\symmatrixpdf{n}$ (resp.~$A\in\symmatrixpsdf{n}$). For a Hilbert
space $\ZZ$, $\langle\cdot,\cdot\rangle$ denotes its inner product,
with the induced norm $\|\cdot\|$. In particular,
$\langle x,y\rangle=x^\intercal y$ for $x,y\in\real^n$, and
$\langle A,B\rangle=\tr(A^\intercal B)$ for real matrices of the same
dimensions, where $\tr$ denotes the trace and $A^\intercal$ the
transpose of $A$. The Frobenius norm of a matrix $A$ is denoted by
$\|A\|$. Given a matrix $B\in\real^{p\times q}$, $\ker B$, $\rank(B)$,
and $B^\dagger$ denote its null space, rank, and Moore--Penrose
pseudoinverse, respectively. For a symmetric matrix $A$,
$\subscr{\eig}{max}(A)$ and $\subscr{\eig}{min}(A)$ denote its largest
and smallest eigenvalues, respectively. Given a subset $\mathcal{D}$
of a vector space, $\spn{\mathcal{D}}$ and $\aff(\mathcal{D})$ denote
its linear span and affine hull, respectively. If $\mathcal{D}$ is a
subspace of an inner-product space, its orthogonal complement is
$\mathcal{D}^\perp:=\setdef{x}{\langle x,y\rangle=0,\ \forall y\in
  \mathcal{D}}$, and its interior as $\interior{\mathcal{D}}$. For a
normed vector space $\ZZ$, $\ZZ^*$ denotes its continuous dual space,
consisting of all continuous linear functionals on $\ZZ$. If $\ZZ$ and
$\mathcal Y$ are normed vector spaces, $\mathbf{B}(\ZZ,\mathcal Y)$
denotes the space of bounded linear operators from $\ZZ$ to
$\mathcal Y$. For an operator $\mathcal O$, $\Image\mathcal O$ denotes
its image.
Given a closed convex subset $\mathcal D$ of
a Hilbert space, $\Pi_{\mathcal D}$ denotes the metric projection onto $\mathcal
D$, which coincides with the orthogonal projection when $\mathcal D$ is a
subspace. For a differentiable scalar function $f$, $\nabla f(z)$ denotes its
gradient, while $\partial_z f(z)$ denotes the Jacobian of a differentiable
vector- or matrix-valued mapping $f$.  Given $S\subseteq\real^n$, $\mathcal
P(S)$ denotes the set of Borel probability measures on $S$. Finally,
$\mathrm{K}^e$ denotes the extended class $\mathrm{K}$ functions, consisting of
continuous, strictly increasing functions $\alpha:\real\to\real$ satisfying
$\alpha(0)=0$.

\section{Problem Formulation}

This section introduces the class of stochastic programs considered in
this work, concerning matrix-constrained, mean-covariance optimization
problems. We start by focusing on distributions with well-defined
first two moments.
\begin{assumption}
  \longthmtitle{Finite mean and covariance}
  \label{assum:finite-moments}
  In what follows, an admissible distribution $\rho\in\PP(\real^n)$ is
  one with finite second-order moments. That is, the mean and
  covariance of an admissible $\rho$, denoted as
  $\mu_\rho := \mathbb{E}^{\rho}[X]\in\real^n$ and
  $\Sigma_\rho:= \mathbb{E}^{\rho}
  \left[(X-\mu_\rho)(X-\mu_\rho)^\intercal\right]
  \in\symmatrices{n}_{\succeq0}$, are finite.  \oprocend
\end{assumption}

The collection of probability distributions satisfying
Assumption~\ref{assum:finite-moments} is denoted by $\PP_2(\real^n)
\subset \PP(\real^n)$.
Over this space, consider the stochastic program
\begin{equation}\label{eq:general-opt}
  \begin{aligned}
    \inf_{\rho\in\PP_2(\real^n)}
    \quad & F(\rho)\\
    \text{s.t.}\quad
    & R_i(\rho)\preceq0,
      \qquad i\in\until{k},
  \end{aligned}
\end{equation}
where $F:\PP_2(\real^n)\to\real$ is the objective functional and
$R_i$ for $i \in \integernonnegative$, are operators defined on
$\PP_2(\real^n)$. The inequalities in~\eqref{eq:general-opt} are
understood with respect to the conical partial order. Scalar
constraints are included as a particular case given by $R_i$ mapping
into the real line $\real$.

In its general form, problem~\eqref{eq:general-opt} is an
infinite-dimensional optimization. For tractability, we assume that
the information required to evaluate, or suitably approximate, its
objective and constraints can be expressed in terms of the first two
moments of the decision distribution.

\begin{assumption}
  \longthmtitle{Mean-covariance reducibility}
  \label{assum:moment-closure}
  The stochastic program~\eqref{eq:general-opt} admits either an exact
  or an approximate mean-covariance representation. Specifically,
  there exist twice continuously differentiable functions, $
  J:\real^n\times\symmatrices{n}\to\real$ and $
  H_i:\real^n\times\symmatrices{n} \to\symmatrices{m_i}$, for
  $i\in\until{k}$, satisfying one of the following:
  \begin{enumerate}
    \item \emph{Exact representation:} for every
      $\rho\in\PP_2(\real^n)$,
      \begin{equation*}
        F(\rho)=J(\mu_\rho,\Sigma_\rho),
        \;
        R_i(\rho) \preceq 0  \ \Leftrightarrow \
        H_i(\mu_\rho,\Sigma_\rho) \preceq 0;
      \end{equation*}

    \item \emph{Approximate representation:} $J(\mu_\rho,\Sigma_\rho)$
      and $H_i(\mu_\rho,\Sigma_\rho) \preceq 0$ are moment-based
      approximations of $F(\rho)$ and $R_i(\rho) \preceq 0$,
      respectively.  \oprocend
  \end{enumerate}
\end{assumption}

The exact representation applies when the objective and constraints
depend on a distribution only through its first two moments. The
approximate representation instead provides a finite-dimensional
surrogate for the original stochastic program. In the latter case, the
safety and optimality guarantees developed in this paper apply to the
resulting surrogate problem; quantifying its approximation error with
respect to~\eqref{eq:general-opt} is beyond the scope of this work.

Under Assumption~\ref{assum:moment-closure}, set
$z = (\mu, \Sigma)\in \real^n \times \symmatrices{n}$. The
optimization problem studied throughout the paper is
\begin{equation}\label{eq:z-opt}
  \begin{aligned}
    \min_{\mu\in\real^n,\;\Sigma\in\symmatrices{n}}
    \quad & J(z) = J(\mu,\Sigma)\\
    \text{s.t.}\quad
    & H_i(z) = H_i(\mu,\Sigma)\preceq0,
      \quad i\in\until{k}.
  \end{aligned}
\end{equation}
An example of matrix-valued constraints is the following.  %

\begin{example}
  \longthmtitle{Covariance admissibility}
  \label{ex:covariance-admissibility}
  An admissible covariance matrix is positive semidefinite; that is
  \begin{equation*}
    \subscr{H}{cov}(\mu,\Sigma)
    =-\Sigma\preceq0.
  \end{equation*}
  Positive definiteness can be ensured by imposing
  \begin{equation*}
   \subscr{H}{pdf}(\mu,\Sigma)
    =-\Sigma+\eta I_n\preceq0,
  \end{equation*}
  where $\eta>0$ is a small prescribed margin. This constraint
  guarantees $\Sigma\succeq\eta I_n\succ0$.  \oprocend
\end{example}

Denote the feasible set of
\eqref{eq:z-opt} by
\begin{equation*}
  \CC
  :=
  \setdef{(\mu,\Sigma)\in\real^n\times\symmatrices{n}}
  {H_i(\mu,\Sigma)\preceq0,\;i\in\until{k}}.
\end{equation*}
This paper addresses the following main problem. 

\begin{problem}
  \longthmtitle{Safe gradient flow for matrix-constrained
    mean-covariance programming}
  \label{prob:kinematic}
  Given the mean-covariance program~\eqref{eq:z-opt}, construct a
  continuous-time modification of its unconstrained gradient flow that
  renders $\CC$ forward invariant.  Specifically, every trajectory of
  this dynamics initialized at $z(0)\in\CC$ should satisfy
  $z(t)\in\CC$, for all $t\geq0$. Moreover, characterize the
  equilibria of the resulting flow in terms of the KKT points of
  \eqref{eq:z-opt}, and establish conditions under which the locally
  minimizing KKT points are asymptotically, (or, exponentially),
  stable.  \oprocend
\end{problem}

\section{Preliminaries}
To obtain the desired safe gradient flows, we need two main
ingredients: differential calculus for functions of the first two
moments and matrix control barrier functions. This section collects
notation and background to this end.

\subsection{Calculus in Mean-Covariance Spaces}
\label{subsec:calculus}
Let the ambient Hilbert space be
$\ZZ = \real^n \times \symmatrices{n}$. The inner product of
$z_1 = (\mu_1,\Sigma_1),$ and $z_2 = (\mu_2,\Sigma_2) \in \ZZ$ is
\begin{equation*}
  \langle z_1, z_2 \rangle_\ZZ
  = \langle \mu_1,
  \mu_2 \rangle + \langle \Sigma_1, \Sigma_2 \rangle
  = \mu_1^\intercal \mu_2 + \tr(\Sigma_1^\intercal \Sigma_2),
\end{equation*}
which induces an associated norm,
$ \| z \|_\ZZ^2 = \| \mu \|^2 + \| \Sigma \|^2$.

Given a differentiable scalar function $F:\ZZ\to\real$, we denote its
gradient with respect to $z=(\mu,\Sigma)$ by
\begin{equation*}
  \nabla_zF(z)
  :=
  \big(\nabla_\mu F(z),\nabla_\Sigma F(z)\big) \in \ZZ.
\end{equation*}
Accordingly, the directional derivative of $F$ at $z$ along
$\xi=(\nu,\Pi)\in\ZZ$ satisfies
$
  DF(z)[\xi]
  =
  \langle\nabla_zF(z),\xi\rangle_{\ZZ}.
$ 
Furthermore, if $F$ is twice differentiable, we denote the second order gradient, with the first direction $\xi$, as
\begin{equation*}
  \partial_{zz} F(z) [\xi] = \nabla_z \big( DF(z)[\xi] \big) \in \ZZ .
\end{equation*}

We extend this notation to differentiable matrix-valued functions
$H:\ZZ\to\symmatrices{m}$, with entries $H(z)=\big(h_{ij}(z)\big)$ as
follows. The derivative of $H$ with respect to $z$ is a tensor whose
$(i,j)$-th component is
\begin{equation*}
  \big(\partial_zH(z)\big)_{ij}
  :=
  \nabla_zh_{ij}(z)
  =
  \big(
    \nabla_\mu h_{ij}(z),
    \nabla_\Sigma h_{ij}(z)
  \big)
  \in\ZZ.
\end{equation*}
For a direction $\xi\in\ZZ$, the directional derivative
$\partial_zH(z)[\xi]\in\symmatrices{m}$ is defined componentwise as
\begin{equation*}
  \big(\partial_zH(z)[\xi]\big)_{ij}
  =
  \left\langle
    \big(\partial_zH(z)\big)_{ij},\xi
  \right\rangle_{\ZZ}.
\end{equation*}

Given $\Lambda=(\lambda_{ij})\in\symmatrices{m}$, we use
$\nabla H(z)^\intercal\Lambda\in\ZZ$ to denote the gradient of the
scalarization $\langle\Lambda,H(z)\rangle$. In particular,
\begin{equation*}
  \nabla H(z)^\intercal\Lambda
  :=
  \nabla_z\langle\Lambda,H(z)\rangle
  =
  \sum_{i,j=1}^{m}
  \lambda_{ij}\big(\partial_zH(z)\big)_{ij}.
\end{equation*}
Thus, $\partial_zH(z)$ maps directions in $\ZZ$ to variations in
$\symmatrices{m}$, while $\nabla H(z)^\intercal$ maps matrix
multipliers back to $\ZZ$. 

For completeness, we provide below the operator-theoretic
interpretation of these two mappings.
\begin{definition}
  \longthmtitle{Fr\'echet differentiability} Let $\mathcal{X}$ and
  $\mathcal{Y}$ be normed vector spaces. A mapping
  $F:\mathcal{X}\to\mathcal{Y}$ is \emph{Fr\'echet differentiable} at
  $x_0\in\mathcal{X}$ if there exists a bounded linear operator
  $DF(x_0):\mathcal{X}\to\mathcal{Y}$ such that
  \begin{equation*}
    \lim_{\|h\|_{\mathcal{X}}\to0}
    \frac{
      \|F(x_0+h)-F(x_0)-DF(x_0)[h]\|_{\mathcal{Y}}
    }{
      \|h\|_{\mathcal{X}}
    }
    =0.
  \end{equation*}
  The operator $DF(x_0)$ is the \emph{Fr\'echet derivative} of $F$
  at~$x_0$.  \oprocend
\end{definition}

\begin{definition}
  \longthmtitle{Adjoint operator} Let $\mathcal{X}$ and $\mathcal{Y}$
  be Banach spaces, and $T:\mathcal{X}\to\mathcal{Y}$ a bounded linear
  operator. Its \emph{adjoint} is the operator
  $T^*:\mathcal{Y}^*\to\mathcal{X}^*$ characterized by
  \begin{equation*}
    \langle Tx,y^*\rangle_{\mathcal{Y},\mathcal{Y}^*}
    =
    \langle x,T^*y^*\rangle_{\mathcal{X},\mathcal{X}^*},
    \qquad
    x\in\mathcal{X},\quad y^*\in\mathcal{Y}^*.
  \end{equation*}
  When the spaces are self-dual, recall the previous pairings coincide
  with their respective inner products.  \oprocend
\end{definition}

Given $H_i:\ZZ\to\symmatrices{m_i}$, for $i \in \until{k}$, define
$H=(H_1,\ldots,H_k):\ZZ\to\SS$, where
$ \SS := \symmatrices{m_1} \times \cdots \times\symmatrices{m_k}$ is
equipped with the inner product
$ \langle Q,R\rangle_{\SS} := \sum_{i=1}^{k}\tr(Q_i^\intercal
R_i)$. Both $\ZZ$ and $\SS$ are finite-dimensional self-dual Hilbert
spaces. Thus, if each $H_i$ is Fr\'echet differentiable, the Fr\'echet
derivative and adjoint of $H$ are denoted
\begin{align*}
  DH(z)& = (\partial_z H_1(z),\dots,\partial_z H_k(z)) \equiv \partial_z H(z), \\ %
  D^*H(z) &=   (\nabla H_1(z)^\intercal,\dots,\nabla H_k(z)^\intercal) \equiv \nabla H(z)^\intercal. %
\end{align*}
Consequently, for arbitrary $Q\in\SS$ and $ p\in\ZZ$
\begin{equation}\label{eq:derivative-adjoint}
  \left\langle
    Q,\partial_zH(z)[p]
  \right\rangle_{\SS}
  =
  \left\langle
    \nabla H(z)^\intercal Q,p
  \right\rangle_{\ZZ}.
\end{equation}

\subsection{Matrix Control Barrier Functions (M-CBFs)}\label{subsec:HOCBF}

To preserve matrix-valued constraints along a continuous-time
dynamics, we employ the M-CBFs of~\cite{PO-YX-RMB-JF-ADA:25}. %

Consider the control-affine system
\begin{equation}\label{eq:control-affine_sys}
  \dot z = f(z) + g(z) u,
\end{equation}
where $z \in \ZZ = \real^n \times \symmatrices{n}$,
$u \in \mathcal{U}$ is a normed vector space, %
and $f: \ZZ \to \ZZ$ and
$g: \ZZ \to \mathbf{B}(\mathcal{U}, \ZZ)$ are vector fields with
sufficient regularity to guarantee well-posedness of the corresponding
trajectories. Let $H: \ZZ \to \symmatrices{m}$ be a continuously
differentiable matrix-valued constraint function with associated
constraint set $\CC = \setdef{z \in \ZZ}{H(z) \preceq 0}$.  As
defined below, safety requires trajectories initialized in
$\CC$ to remain in this set for all subsequent times.
\begin{definition}[Forward Invariance]
    A set $\CC \subseteq \ZZ$ is \emph{forward invariant}
    with respect to~\eqref{eq:control-affine_sys} %
    if every trajectory initialized at $z(0)\in\CC$ satisfies
    $z(t) \in \CC$,  $\forall \, t \geq 0$.  \oprocend
\end{definition}

The Lie derivatives of $H$ along $f$ and $g$ are the operators
$\Lie_f H(z) := \partial_z H(z) [f(z)] \in \symmatrices{m}$ and
$\Lie_g H(z) := \partial_z H(z) [g(z)] \in
\mathbf{B}(\mathcal{U}, \symmatrices{m})$, respectively. Thus, for a
fixed input $u\in\mathcal{U}$,
$ \Lie_gH(z)u = \partial_zH(z)[g(z)u] \in\symmatrices{m}$. The
corresponding control barrier function is constructed as follows.

\begin{definition}
  \longthmtitle{Matrix control barrier function}
  \label{def:MCBF}
  A continuously differentiable function $H:\ZZ\to\symmatrices{m}$ is a
  \emph{matrix control barrier function (M-CBF)} for
  system~\eqref{eq:control-affine_sys} if there exists $\alpha\in\mathrm{K}^{e}$
  such that, for every $z\in\ZZ$, there exists an input $u\in\mathcal{U}$
  satisfying
  \begin{equation}\label{eq:MCBF-condition}
    \Lie_fH(z)+\Lie_gH(z)u+\alpha(H(z))
    \preceq0.
  \end{equation}
  If the input can be selected so that
  \eqref{eq:MCBF-condition} holds strictly, namely,
  \begin{equation*}
    \Lie_fH(z)+\Lie_gH(z)u+\alpha(H(z))
    \prec0,
  \end{equation*}
  then $H$ is said to be a \emph{valid M-CBF}.
  \oprocend
\end{definition}

\begin{theorem}
  \longthmtitle{Forward invariance, adapted
    from~\cite{PO-YX-RMB-JF-ADA:25}}
  \label{thm:MCBF}
  Let $H$ be a M-CBF for system~\eqref{eq:control-affine_sys}, and
  suppose that the closed-loop system is well posed. If a feedback law
  $u:\ZZ\to \mathcal{U}$ satisfies $ \Lie_fH(z)+\Lie_gH(z)u(z)+\alpha(H(z))
  \preceq0 $ for all $z\in\ZZ$, then every trajectory initialized at a
  point satisfying $H(z(0))\preceq0$ remains in $\CC$ for all
  $t\geq0$.
  \oprocend
\end{theorem}

We further specialize these constructions to
$ \ZZ=\real^n\times\symmatrices{n} $. Consider a control-affine system
in $z = (\mu,\Sigma)$. We split the control input into mean and
covariance, $u = (u_\mu, u_\Sigma)$, driven by vector fields
$f = (f_\mu, f_\Sigma)$ and $g = (g_\mu, g_\Sigma)$ as follows
\begin{equation*}
    \begin{bmatrix} \dot{\mu} \\ \dot{\Sigma} \end{bmatrix} = 
    \begin{bmatrix} f_\mu(\mu, \Sigma) \\ f_\Sigma(\mu, \Sigma) \end{bmatrix} + 
    \begin{bmatrix} g_\mu(\mu, \Sigma) u_\mu \\ 
    g_\Sigma(\mu, \Sigma) u_\Sigma \end{bmatrix}.
\end{equation*}
For a matrix-valued constraint function $H: \ZZ \to \symmatrices{m}$ with scalar
entries $h_{ij}(\mu, \Sigma)$, the Lie derivative $\Lie_f H(\mu, \Sigma)$
evaluates to a symmetric matrix in $\symmatrices{m}$. Using the standard
Frobenius inner product defined in Section~\ref{subsec:calculus}, the $(i,j)$-th
entry of the Lie derivative reduces to
\begin{align*}
    (\Lie_f H(\mu, \Sigma))_{ij} 
    &= \nabla_\mu h_{ij}^\intercal f_\mu + 
    \tr(\nabla_\Sigma h_{ij}^\intercal f_\Sigma).
\end{align*}
By defining the stacked autonomous vector field $F(\mu, \Sigma) = \big[ 
f_\mu^\intercal, f_\Sigma^\intercal \big]^\intercal \in 
\ZZ$, this operation can be concisely represented using the tensor 
Jacobian $\partial_{(\mu,\Sigma)} H$ as
\begin{equation*}
    (\Lie_f H(\mu, \Sigma))_{ij} = \Big\langle \Big( \partial_{(\mu,\Sigma)} H 
    \Big)_{ij}, F(\mu, \Sigma) \Big\rangle_\ZZ.
\end{equation*}
Similarly, the Lie derivative with respect to the control vector field $g$,
denoted $\Lie_g H(\mu, \Sigma) u$, yields an $m \times m$ matrix for any fixed
input pair $(u_\mu, u_\Sigma)$, with entries
\begin{align*}
    (\Lie_g H(\mu, \Sigma) u)_{ij} 
    &= \nabla_\mu h_{ij}^\intercal (g_\mu u_\mu) + 
    \tr\big(\nabla_\Sigma h_{ij}^\intercal (g_\Sigma u_\Sigma)\big).
\end{align*}
\section{Optimality conditions for Matrix Constrained
Mean-Covariance Programming} \label{sec:Optimality} 

To relate the equilibria of a safe gradient flow to the solutions of a
mean-covariance program, we first establish the corresponding
first-order optimality conditions. Although multiplier rules for
cone-constrained programs are available in abstract vector spaces,
here we provide an explicit characterization that relies on the
constraint geometry induced by multiple nonlinear matrix inequalities.

Put $z = (\mu, \Sigma) \in \ZZ$, and assume that the objective
$J: \ZZ \to \real$ and $H_i: \ZZ \to \symmatrices{m_i}$,
$i \in \until{k}$ in problem~\eqref{eq:z-opt} are continuously
differentiable. Define the shorthands
$\SS := \symmatrices{m_1} \times \cdots \times \symmatrices{m_k}$,
$\SSnsd := \symmatrixnsdf{m_1} \times \cdots \times
\symmatrixnsdf{m_k}$,
$\SSpsd = \symmatrixpsdf{m_1} \times \cdots \times
  \symmatrixpsdf{m_k} $, 
  and
introduce the aggregate constraint map
$H(z) := \bigl( H_1(z), \ldots, H_k(z) \bigr) \in \SS$. Thus, the
feasible set is equivalent to the safe set as
$\CC := \setdef{z \in \ZZ}{H(z) \in \SSnsd}$.

We begin by introducing tangent objects, which appear later in the
characterization of constraint qualifications. 
\begin{definition}
  \longthmtitle{Tangent vector}
  Let $\mathcal{B}\subseteq\ZZ$ and $z\in\mathcal{B}$. A vector
  $d\in\ZZ$ is a \emph{(Bouligand) tangent vector} to $\mathcal{B}$ at
  $z$ if there exist sequences $\{z_\ell\}\subseteq\mathcal{B}$ and
  $\{\tau_\ell\}\subseteq\real_{>0}$ such that $z_\ell\to z$, $
  \tau_\ell\to 0$ and $ \frac{z_\ell-z}{\tau_\ell}\to d$. \oprocend
\end{definition}

\begin{definition}\label{def:Tangent-Cone}
  \longthmtitle{Tangent and Pseudotangent Cones} The
  \emph{(Bouligand's) tangent cone} to $\mathcal{B} \subseteq \ZZ$ at $z \in \mathcal{B}$ is defined
  as the set of all tangent vectors to $\mathcal{B}$ at $z$, denoted as
  $\tangentcone{\mathcal{B}}{z}$. The pseudotangent cone to $\mathcal{B}$ at $z$ is
  the closure of the convex hull of the tangent cone, denoted as
  $\pseutancone{\mathcal{B}}{z}$. 
  \oprocend
\end{definition}

The Lagrangian of problem~\eqref{eq:z-opt} with
$\Lambda \in \SS_{\succeq 0}$ is
  \begin{equation*}
    L(z,\Lambda) = J(z) + \sum_{i=1}^k \langle H_i(z), \Lambda \rangle.
  \end{equation*}

  Next we define a Karush-Kuhn-Tucker point for the mean-covariance
  program~\eqref{eq:z-opt}.
\begin{definition}\label{def:KKT}
  \longthmtitle{Karush-Kuhn-Tucker (KKT) Point}
  A feasible point $\subscr{z}{KKT}$ is a \emph{KKT point} of
  problem~\eqref{eq:z-opt} if $\subscr{z}{KKT} \in \CC$ and there exist dual
  variables $\widehat{\Lambda} = \bigl( \widehat{\Lambda}_1, \ldots,
  \widehat{\Lambda}_k \bigr) \in \SS_{\succeq 0}$, such that the following
  conditions hold
  \begin{equation*}
    \begin{aligned}
        &\nabla L(\subscr{z}{KKT}, \widehat{\Lambda}) 
        = 
        \nabla J(\subscr{z}{KKT}) + 
        \sum_{i=1}^k 
        \nabla H_i(\subscr{z}{KKT})^\intercal \widehat{\Lambda}_i = 0,\\
        &\langle \widehat{\Lambda}_i, H_i(\subscr{z}{KKT}) \rangle = 0, \; \widehat{\Lambda}_i \in \symmatrixpsdf{m_i},\quad \forall\,i\in \until{k}.
    \end{aligned}
  \end{equation*}
  Such $(\subscr{z}{KKT}, \widehat{\Lambda})$ is called a \emph{KKT
    pair}.  Note that in general, the dual KKT variable
  $\widehat{\Lambda}$ is not unique and we denote the set of such
  multipliers as $\MM(\subscr{z}{KKT}) \subseteq \SSpsd$. \oprocend
  \end{definition}
  Below, we guarantee the existence of KKT points via an extension of
  the Magasarian--Fromovitz Constraint Qualification (MFCQ) expressed
  in terms of the null spaces of the active matrix constraints,  
  cf.~Definition~\ref{def:MFCQ}. This form of the MFCQ is equivalent to
  the conical Robinson's Constraint Qualification (RCQ), as
  characterized in Remark~\ref{lem:RCQ}. 

  \begin{definition} [Matrix MFCQ]
  \label{def:MFCQ}
  For $z\in\ZZ$, let the index set of active constraints at $z$~be defined as
  \begin{equation*}
    \activeset(z) :=
    \setdef{i\in\until{k}}
    {\subscr{\eig}{max}\bigl(H_i(z)\bigr)=0}.
  \end{equation*}
  The \emph{matrix Mangasarian--Fromovitz Constraint Qualification} holds at $z$
  if $H_i(z) \preceq 0 $ for $i \in \until{k}$ and there exists a direction
  $d\in\ZZ$ such that
  \begin{equation}\label{eq:MFCQ}
    p^\intercal
    \bigl( \partial_z H_i(z)[d] \bigr) p <0,
  \end{equation}
  for every $i\in \activeset(z)$ and every $p\in\ker H_i(z)\setminus\{0\}$. 
  \oprocend
\end{definition}

\begin{lemma}
  \label{lem:RCQ} 
  \longthmtitle{Robinson's constraint qualification} Consider the
  constraint cone $\SSnsd$ and constraint map $H(z)$.  From a conical
  perspective, Definition~\ref{def:MFCQ} is equivalent to
  the \emph{Robinson's Constraint Qualification}~\cite{SMR:76}
  \begin{equation}
    0 \in \operatorname{int} \left(H(z)+\partial_zH(z)[\ZZ]-\SSnsd \right).
    \tag{\text{RCQ}}
  \end{equation}
  This is also equivalent to
  $\partial_zH(z)[\ZZ] + \tangentcone{\SSnsd}{H(z)} = \SS. $ \oprocend

\end{lemma}

Besides the MFCQ at feasible points, in our convergence analysis of
Section~\ref{sec:SGF}, we use an extended condition defined at
infeasible points. To this end, let
$\mathcal{I}_+(z) := \setdef{i\in\until{k}}
{\subscr{\eig}{max}\bigl(H_i(z)\bigr)>0}$ denote the index set of
strictly violated matrix constraints.
\begin{definition}
  [Matrix EMFCQ]
  \label{def:EMFCQ}  
  Let $z\in\ZZ$ be a non-necessarily feasible vector, and $\violateset(z) =
  \activeset(z) \cup \mathcal{I}_+(z)$. For each $i \in \violateset(z)$,
    denote the eigenspace of the non-negative eigenvalues of $H_i$ as
  $\mathcal{H}_i^{\ge 0}$. The \emph{matrix Extended MFCQ} holds at $z$ if there
  exists $d\in\ZZ$ such that
  \begin{equation*}
    p^\intercal \big(\partial_z H_i(z) [d] \big) p < 0,
  \end{equation*}
  for every $i \in \mathcal{I}_{\ge 0}(z)$ and every $p \in
  \mathcal{H}_i^{\ge 0} \setminus \{ 0 \}$. 
  \oprocend
\end{definition}

\begin{proposition}\label{prop:MFCQ-multipliers}
  \longthmtitle{Existence and boundedness of KKT
    multipliers~\cite[Theorem~3.9]{JFB-AS:13}} Let $\zstar\in\CC$ be a
  local minimizer of problem~\ref{eq:z-opt}. If the MFCQ holds at
  $\zstar$, then the set of KKT multipliers associated with $\zstar$
  is nonempty and bounded.  \oprocend
\end{proposition}

We provide a directly applicable characterization of optimality in
terms of the matrix MFCQ in the following result.
\begin{theorem}\label{thm:CQ-KKT} \longthmtitle{Optimality Conditions}
  Assume that $\CC$ is non-empty, and $\zstar$ is a local minimum of
  problem~\ref{eq:z-opt}. If the matrix MFCQ holds at $\zstar$, then
  $\zstar$ is a KKT point.  Furthermore, if the objective function $J$
  is convex 
  and the feasible set
  $\CC$ is convex, then the KKT conditions are also sufficient: any
  KKT point $\zstar$ is a global minimum of the problem.
\end{theorem}
\begin{proof}
  See Appendix~\ref{appendix:A}.
\end{proof}

\section{Safe Gradient Flow for Matrix-Constrained Mean-Covariance Programming}
\label{sec:SGF} We now address our main problem statement. Our
objective is to modify the unconstrained gradient flow
for~\eqref{eq:z-opt} while preserving the matrix inequalities that
define $\CC$.

\subsection{Mean-Covariance SGF}
\label{subsec:SGF-construction}
The nominal gradient flow associated with the twice Fr\'echet
differentiable objective $J$ is
$
  \dot z = -\nabla J(z).
$
Following the Banach CBFs~\cite{XG-GP-SB-SM:25} or Matrix
CBFs~\cite{PO-YX-RMB-JF-ADA:25}, we extend the Safe Gradient Flow
(SGF)~\cite{AA-JC:24-tac} approach by introducing matrix-valued correction
terms. That is, consider
\begin{align}\label{eq:perturbed-flow}
  \dot{z} =   \begin{bmatrix} \dot{\mu}^\intercal, \; \dot{\Sigma}^\intercal
  \end{bmatrix}^\intercal = -\nabla J(z) - \sum_{i=1}^k \nabla  H_i^\intercal (z)\Lambda_i,
\end{align}
where $\Lambda_i\in\symmatrixpsdf{m_i}$ are matrix-valued correction
multipliers. 
For a fixed parameter $\alpha>0$, the M-CBF condition associated with
the $i$-th constraint is
\begin{equation}\label{eq:SGF-barrier-condition}
  \partial_zH_i(z)[\dot z]
  \preceq
  -\alpha H_i(z).
\end{equation}
Substituting~\eqref{eq:perturbed-flow} into
\eqref{eq:SGF-barrier-condition} gives
{\small
\begin{equation}\label{eq:mcbf}
  -
  \sum_{j=1}^{k}
  \partial_zH_i(z)
  \left[
    \nabla H_j(z)^\intercal\Lambda_j
  \right]
  \preceq
  \partial_zH_i(z)[\nabla J(z)]
  -
  \alpha H_i(z),
\end{equation}
}
for every $i\in\until{k}$.
Write $\Lambda=(\Lambda_1,\ldots,\Lambda_k)\in\SS$ for
compactness. Define the admissible multiplier set
\begin{equation*}
  K_\alpha(z)
    := \left\{ \Lambda\in\SS \left|
    \begin{aligned}
      &\,\forall i\in\until{k}, \qquad \Lambda_i \succeq 0,\\
      &-\sum_{j=1}^{k} \partial_z H_i(z) \left[ \nabla H_j(z)^\intercal \Lambda_j \right]\\
      &\preceq
      \partial_zH_i(z)[\nabla J(z)]
      -
      \alpha H_i(z)
  \end{aligned}
    \right.
  \right\}.
\end{equation*}

The following result establishes feasibility of these matrix barrier
conditions near the feasible set.
\begin{lemma}
  \longthmtitle{Validity of the matrix CBFs under MFCQ}
  \label{lem:MCBF-MFCQ}
  Consider problem~\eqref{eq:z-opt} and suppose that the MFCQ holds at
  every $z\in\CC$. Then, there exists an open set
  $\mathcal{O}\supseteq\CC$ such that $K_\alpha(z)$ has a
  nonempty interior for every $z\in\mathcal{O}$. Consequently, the
  matrix functions $H_i$ define valid M-CBFs on $\mathcal{O}$ relative
  to the multiplier input space $\SS$.
\end{lemma}
\begin{proof}
    See Appendix~\ref{appendix:B}.
\end{proof}
The \textit{multiplier-based SGF} selects the smallest correction to the
nominal gradient flow:
\begin{equation}\label{eq:SGF-1}
  \Lambda(z)
  \in
  \operatorname*{argmin}_{\Psi\in K_\alpha(z)}
  \frac{1}{2}
  \Big\|
    \sum_{i=1}^{k}
    \nabla H_i(z)^\intercal\Psi_i
  \Big\|_{\ZZ}^{2}.
\end{equation}
With Lemma~\ref{lem:MCBF-MFCQ}, the above optimization is feasible
under the matrix MFCQ. Together with~\eqref{eq:perturbed-flow}, this
construction modifies the nominal gradient flow only to the extent
required by the matrix barrier conditions.

\subsection{Equivalent Formulations and Equilibria}
\label{subsec:SGF-equivalence}
An equivalent, more direct construction, selects the velocity
itself. Define the \emph{SGF quadratic program~(SGF-QP)}
  \begin{align}\label{eq:SGF-2}
    \mathcal{G}_\alpha(z) & := \argmin_{\Xi \in \ZZ}
                            \frac{1}{2 }\Big\| \Xi + \nabla J(z) \Big\|_\ZZ^2  \\
  \text{s.t. } F_i(\Xi;z) & :=    
                            \partial_{z} H_i(z) [\Xi]
                            + \alpha H_i(z) \preceq 0, \; i \in \until{k}. \nonumber
  \end{align}
    The
  \emph{Mean-Covariance Safe Gradient Flow~(MC-SGF)} is the autonomous
  system
\begin{equation}\label{eq:SGF-dynamics}
  \dot z=\mathcal{G}_\alpha(z).
\end{equation}

\begin{remark}
  The SGF-QP~\eqref{eq:SGF-2} is a type of mean covariance
  optimization, but in the variable
  $\Xi \in \mathcal{Z}$.  Consequently, all constraint qualification
  definitions introduced for~\eqref{eq:z-opt} will also be applicable
  to the SGF-QP~\eqref{eq:SGF-2}. This does not mean that if certain
  constraint qualification holds at $z$ for~\eqref{eq:z-opt}, the
  analogous qualification will hold at $\Xi$
  for~\eqref{eq:SGF-2}. \oprocend
\end{remark}

\begin{proposition}
  \longthmtitle{Feasibility and uniqueness of the equivalent SGF}
\label{prop:SGF2-feasibility}
If the MFCQ holds at $z$, then problem~\eqref{eq:SGF-2} is strictly
feasible and admits a unique global minimizer.
\end{proposition}

\begin{proof}
  By Lemma~\ref{lem:MCBF-MFCQ}, the matrix MFCQ guarantees the
  existence of a strictly feasible $\bar{\Lambda}\in
  K_\alpha(z)$. Define
\begin{equation*}
  \overline{\Xi}
  :=
  -\nabla J(z)
  -\sum_{j=1}^k
  \nabla H_j(z)^\intercal\bar{\Lambda}_j .
\end{equation*}
From the definition of $K_\alpha(z)$, for every $i\in\until{k}$,
{\small
\begin{equation*}
  -\sum_{j=1}^k
  \partial_zH_i(z)
  [\nabla H_j(z)^\intercal\bar{\Lambda}_j]
  \prec
  \partial_zH_i(z)[\nabla J(z)]-\alpha H_i(z).
\end{equation*}
} Consequently, $  \partial_zH_i(z)[\overline{\Xi}] \prec -\alpha
  H_i(z)$ for $i\in\until{k}$. Hence, $\overline{\Xi}$ is strictly
  feasible for problem~\eqref{eq:SGF-2}. The feasible set
  of~\eqref{eq:SGF-2} is closed and convex, whereas its objective is
  coercive and strongly convex in $\Xi$. Therefore, the problem admits
  a unique global minimizer.
\end{proof}

The relationship between the multiplier and velocity formulations is
summarized in the next proposition.
  \begin{proposition}\label{prop:eq-of2SGF}
    \longthmtitle{Equivalence of the two SGF constructions} 
    Suppose that problem~\eqref{eq:SGF-2} is feasible at $z$ and that
    its unique minimizer admits a Lagrange multiplier. Then
    \begin{enumerate}
    \item Every Lagrange multiplier $\Lambda$ associated with
      problem~\eqref{eq:SGF-2} solves~\eqref{eq:SGF-1};
    \item Every solution $\Lambda(z)$ of~\eqref{eq:SGF-1}
      establishes, through~\eqref{eq:perturbed-flow}, the
      closed-loop dynamics $\mathcal{G}_\alpha(z)$ defined
      by~\eqref{eq:SGF-2}.
    \end{enumerate}
    If, in addition,  the MFCQ holds at $z \in \mathcal{C}$, then
    \begin{enumerate}
      \item[3)] $\mathcal{G}_\alpha(z) = 0$ iff $z$ is a KKT point of
      problem~\eqref{eq:z-opt};
    \item[4)] Every KKT multiplier $\Lambda$ of problem~\eqref{eq:z-opt}
      at $z$ is a Lagrange multiplier of~\eqref{eq:SGF-2} at $\Xi=0$
      and solves~\eqref{eq:SGF-1}. Consequently, one may select
      $\Lambda(z)=\Lambdastar$.
    \end{enumerate} 
  \end{proposition}
  \begin{proof}
    See Appendix~\ref{appendix:C}.
  \end{proof}
\begin{remark}
  Note that the optimization problem~\eqref{eq:SGF-1} might have
  non-unique solutions since the $\nabla H_i(z)^\intercal$ might be a
  surjective operator. However, problem~\eqref{eq:SGF-2} has a unique
  solution if its feasible set is non-empty, as it is a strictly
  convex quadratic program subject to linear constraints.  \oprocend
\end{remark}

The SGF construction simultaneously provides safety and an
equilibrium characterization.

\begin{corollary}
  \longthmtitle{Forward invariance and equilibrium characterization}
  \label{cor:SGF-safety}
  Suppose that the MFCQ holds on $\CC$. Then,$\CC$ is forward
  invariant under \eqref{eq:SGF-dynamics}. Any equilibria of the SGF
  in $\CC$ is the KKT point of problem~\eqref{eq:z-opt}.
\end{corollary}
\begin{proof}
  Forward invariance follows from Theorem~\ref{thm:MCBF}. The rest of
  the statement follows from Proposition~\ref{prop:eq-of2SGF}.
\end{proof}

\subsection{Stability of the isolated KKT points}
\label{subsec:stability}

In this subsection, we study the local stability of the SGF dynamics near
isolated KKT points of problem~\eqref{eq:z-opt}. We first establish the local
regularity of the SGF vector field, then investigate its local asymptotic and
exponential stability under suitable conditions. To this end, we introduce the
following spectral notations.

For each $i\in\until{k}$, let $\mathcal H_i^+(z)$, $\mathcal
H_i^0(z)$, and $\mathcal H_i^-(z)$ denote the positive, zero, and
negative eigenspaces of $H_i(z)$, respectively, with dimensions
$r_i^+(z)$, $r_i^0(z)$, and $r_i^-(z)$.  Let
$U_i^+(z)\in\real^{m_i\times r_i^+(z)}$, $U_i^0(z)\in\real^{m_i\times
r_i^0(z)}$, and $U_i^-(z)\in\real^{m_i\times r_i^-(z)}$ have
orthonormal columns spanning these respective subspaces. Since
$H_i(z)$ is symmetric and hence diagonalizable, $r_i^0(z)=\dim\ker
H_i(z)$ is both the geometric and algebraic multiplicity of the zero
eigenvalue. The corresponding orthogonal projectors are $\Pi_{\mathcal
H_i^+(z)}=U_i^+(z)U_i^+(z)^\intercal$, $\Pi_{\mathcal
H_i^0(z)}=U_i^0(z)U_i^0(z)^\intercal$, and $\Pi_{\mathcal
H_i^-(z)}=U_i^-(z)U_i^-(z)^\intercal$. We also set $\mathcal
H_{i}^{\ge0}(z):=\mathcal H_i^+(z)\oplus \mathcal H_i^0(z)$. The
signed matrix parts $H_i^+(z):=\Pi_{\mathcal{H}_i^+}(H_i(z))$ and
$H_i^-(z):=\Pi_{\mathcal{H}_i^-}(H_i(z))$ satisfy
$H_i(z)=H_i^+(z)+H_i^-(z)$. 
At a fixed reference point
$\zstar$, we abbreviate $r_i:=r_i^0(\zstar)$.

Define the residual mapping

{\small
\begin{equation}\label{eq:SGF-KKT-residual}
  R(\Xi,\Lambda;z):=
  \begin{bmatrix}
    \Xi+\nabla J(z)+\sum_{i=1}^k\nabla H_i(z)^\intercal\Lambda_i\\
    \Lambda-\Pi_{\SSpsd}\!\bigl(
      \Lambda+\partial_zH(z)[\Xi]+\alpha H(z)\bigr)
  \end{bmatrix}.
\end{equation}
}
Here, $\Lambda$ denotes the Lagrangian multiplier of
the SGF-QP~\eqref{eq:SGF-2}.
Observe that $R(\Xi,\Lambda;z)=0$ characterizes the KKT conditions
of SGF-QP~\eqref{eq:SGF-2}. This residual mapping will be used to
establish the local regularity of the SGF vector field.

We next introduce the constraint nondegeneracy condition
from~\cite{DS:06-mor}, which plays a central role in the subsequent
regularity and stability analysis.
\begin{definition}
  [Constraint nondegeneracy]
  \label{def:nondegen}
  Consider a mean-covariance optimization as in~\eqref{eq:z-opt}. A
  feasible point $z\in\CC$ satisfies the \emph{constraint nondegeneracy
    (CND)} if
  \begin{equation*}
    \partial_z H(z) [\ZZ] +
    \linearspace \big(
      \tangentcone{\SSnsd}{H(z)}
    \big)
    = \SS,
  \end{equation*}
  where $\linearspace(\mathcal{X})$ denotes the largest linear subspace
  contained in a cone $\mathcal{X}$. \oprocend
\end{definition}

\begin{proposition}
  [Constraint regularity under CND]
  \label{prop:CND-MFCQ}
  Let $z\in\CC$ satisfy the CND of a mean-covariance
  program as in~\eqref{eq:z-opt}. Then,the matrix MFCQ holds at $z$.
  Moreover, there exists an open neighborhood $\mathcal
  N_z\subseteq\ZZ$ such that the matrix EMFCQ of
  Definition~\ref{def:EMFCQ} holds at every $\tilde z\in\mathcal N_z$.
\end{proposition} 
\begin{proof}
  See Appendix~\ref{appendix:D}.
\end{proof}

We next introduce the following definitions to show the local
Lipschitz continuity of the SGF.
\begin{definition}
  [Approximated Critical Cone~\cite{DS:06-mor}]
  \label{def:app-critical}
  Let $\zstar$ be a KKT point of problem~\eqref{eq:z-opt} and $\MM(\zstar)$ its
  set of KKT multipliers. 
  For each $\Lambda\in\MM(\zstar)$, let
  $A_i^\Lambda:=H_i(\zstar)+\Lambda_i$, and let $Q_{i,0}^\Lambda$ and
  $Q_{i,+}^\Lambda$ have orthonormal columns spanning the zero and positive
  eigenspaces of $A_i^\Lambda$, respectively. Define

  {\small
  \begin{equation}
      \app(\zstar,\Lambda)
      := \Bigg\{ d \in \ZZ
      \; \Bigg| \;
      \begin{array}{l}
        (Q_{i,0}^\Lambda)^\intercal
        \partial_z H_i(\zstar)[d]
        Q_{i,+}^\Lambda =0, \; \forall i \\
        (Q_{i,+}^\Lambda)^\intercal
        \partial_z H_i(\zstar)[d]
        Q_{i,+}^\Lambda =0, \; \forall i
      \end{array}
      \Bigg\}. \notag
    \end{equation}
  }
  The \emph{approximated critical cone} is
  \begin{equation}
  \widehat{\criticalcone}(\zstar)
  :=\bigcap_{\Lambda\in\MM(\zstar)}\app(\zstar,\Lambda)
  \tag*{\oprocend}
  \end{equation}
\end{definition}
\begin{definition}
  \longthmtitle{Strong Second-order sufficient conditions~\cite{DS:06-mor}}
  \label{def:NLSDP-SOSC}
  Consider a mean-covariance programming problem as
  in~\eqref{eq:z-opt}. %
  For a KKT pair $(\zstar,\Lambda)$ and $d\in\ZZ$, define the
  curvature-corrected second-order form 
  \begin{align}
    \mathfrak{q}(\zstar,\Lambda;d):={}&
      \langle d,\partial_{zz}^2 L(\zstar, \Lambda)[d]\rangle_\ZZ
      \label{eq:second-order-form}
      \\
      &\hspace{-5em}
      -2\sum_{i=1}^k\big\langle\Lambda_i,
      \big(\partial_zH_i(\zstar)[d]\big)H_i(\zstar)^\dagger
      \big(\partial_zH_i(\zstar)[d]\big)\big\rangle.
      \notag
  \end{align}
  The \emph{Strong Second-Order Sufficient Condition (SSOSC)} holds at
  a KKT point $\zstar$ if
  $\sup_{\Lambda\in\MM(\zstar)}\mathfrak{q}(\zstar,\Lambda;d)>0$ for
  every $d\in \widehat{\criticalcone}(\zstar)\setminus\{0\}$.
  \oprocend
\end{definition}

The CND, via the previous SSOSC, will help us establish that the SGF
$\mathcal{G}_\alpha(z)$ is locally Lipschitz.
\begin{theorem}
  \longthmtitle{Local Lipschitz continuity of MC-SGF}
  \label{thm:SGF-CND-Lipschitz}
  Let $\zstar$ be a KKT point of~\eqref{eq:z-opt} at which the CND holds.
  Then, there exists an open neighborhood $\mathcal
  N_{\zstar}\subseteq\ZZ$ such that SGF-QP~\eqref{eq:SGF-2} admits a
  unique solution for every $z\in\mathcal N_{\zstar}$, and $\mathcal
  G_\alpha(z)$ is Lipschitz continuous on $\mathcal N_{\zstar}$. 
\end{theorem}
\begin{proof}
  First, given the assumptions of the theorem, we verify that CND and
  SSOSC conditions hold for the SGF-QP~\eqref{eq:SGF-2}. With these we
  will be able to apply an inverse function theorem to conclude the
  result. Let $(\zstar,\Lambdastar)$ be a KKT pair of
  problem~\eqref{eq:z-opt}. By Proposition~\ref{prop:eq-of2SGF},
  $(\Xi,\Lambda)=(0,\Lambdastar)$ satisfies
  $R(0,\Lambdastar;\zstar)=0$ (see~\eqref{eq:SGF-KKT-residual} for the
  definition of $R$). For fixed $\zstar$, we have $F_i(\Xi;\zstar)
  \preceq 0$ (see~\eqref{eq:SGF-2} for definition of $F_i$). Since
  $F_i(0;\zstar)=\alpha H_i(\zstar)$ and $\partial_\Xi
  F_i(0;\zstar)=\partial_zH_i(\zstar)$, the CND of
  problem~\eqref{eq:z-opt} at $\zstar$ implies that the CND of the
  SGF-QP~\eqref{eq:SGF-2} holds at $\Xi=0$.
  Next, we check the SSOSC for the SGF-QP~\eqref{eq:SGF-2}.

  Put $B_i(d):=\partial_zH_i(\zstar)[d]$. Then, the
  curvature-corrected second-order form $\mathfrak{q}$ for the
  SGF-QP~\eqref{eq:SGF-2}, defined analogously to
  \eqref{eq:second-order-form}, satisfies
  \begin{align*}
    \|d\|_\ZZ^2
    -2\sum_{i=1}^k
    \big\langle\Lambda_i^\star ,
    B_i(d)F_i(0;\zstar)^\dagger B_i(d)\big\rangle
    \geq\|d\|_\ZZ^2>0,
  \end{align*}
  for every $d\neq0$, since $F_i(0;\zstar)^\dagger\preceq0$ and
  $\Lambda_i^\star \succeq0$. 
  Hence, the SSOSC holds for the SGF-QP~\eqref{eq:SGF-2} at any $\Xi$
  and $z$.
  By~\cite[Proposition~3.2]{DS:06-mor}, the CND and SSOSC imply that
  every element $V$ of the Clarke generalized Jacobian\footnote{For a
  locally Lipschitz mapping $F$, its Clarke generalized Jacobian at
  $x$ is $\partial^C F(x):=
  \operatorname{co}\setdef{\lim_{j\to\infty}DF(x_j)}{ x_j\to x,\
  F\text{ is differentiable at }x_j}$, where $\operatorname{co}$
  denotes the convex hull. 
} $\partial^C_{(\Xi,\Lambda)} R(0,\Lambdastar;\zstar)$ is nonsingular;
i.e., $ V[\delta\Xi,\delta\Lambda]=0 $ implies that
$(\delta\Xi,\delta\Lambda)=(0,0). $ Since $J$ and $H_i$ are twice
continuously differentiable and
$\Pi_{\symmatrixpsdf{m_i}}$ %
is globally Lipschitz for each $i$, the KKT residual $R$ is locally
Lipschitz continuous in $(\Xi,\Lambda,z)$.

Now we apply Clarke's inverse function
theorem~\cite[Theorem~4G.1]{AD-RR:14}. Consider the augmented mapping
$\widetilde{R}(\Xi, \Lambda, z) = \big(R(\Xi,\Lambda;z), z \big)$,
which is locally Lipschitz continuous at
$(0,\Lambdastar,\zstar)$. We show that every element
$W\in\partial^C\widetilde R (0,\Lambdastar,\zstar)$ is nonsingular.
  Let $W[\delta\Xi,\delta\Lambda,\delta z]=0$. Since the last
  component of $\widetilde R$ is the identity mapping on $\ZZ$, we
  immediately obtain $\delta z=0$. By the generalized Jacobian chain
  rule, there is $P\in\partial^C\Pi_{\SSpsd}(\Lambdastar+\alpha
  H(\zstar))$ such that
  \begin{equation*}
    \delta\Xi + \nabla H(\zstar)^\intercal \delta\Lambda = 0, \; 
    \delta\Lambda - 
    P(\delta\Lambda + \partial_zH(\zstar) [\delta\Xi])=0.
  \end{equation*}

  These equations characterize the kernel of a generalized Jacobian
  element of $R(\cdot,\cdot;\zstar)$. By the preceding nonsingularity
  result under CND and SSOSC, they imply $\delta\Xi=0$ and
  $\delta\Lambda=0$. Thus, $W$ is injective. Further, since
  $\widetilde R$ maps the finite-dimensional Hilbert space
  $\ZZ\times\SS\times\ZZ$ into itself, $W$ is nonsingular. Clarke's
  inverse function theorem therefore provides a locally Lipschitz
  inverse $\widetilde R^{-1}$ near $(0,\zstar)$. Consequently, there
  exists a locally unique Lipschitz continuous mapping
  $z\mapsto(\Xi(z),\Lambda(z))$ satisfying $R(\Xi(z),\Lambda(z);z)=0$
  for every $z$ sufficiently close to $\zstar$. Since the SGF-QP is
  convex with a strictly convex objective, its KKT conditions imply
  that $\Xi(z)=\mathcal G_\alpha(z)$. This completes the proof.
\end{proof}

We now establish local asymptotic stability, without requiring the
initial condition to satisfy the matrix constraints.
\begin{theorem}
  \longthmtitle{Local asymptotic stability}
  \label{thm:stability}
  Let $\zstar$ be a local minimizer and an isolated KKT point
  of~\eqref{eq:z-opt}. Suppose that the CND holds at $\zstar$. Then
  $\zstar$ is a locally asymptotically stable equilibrium of the
  MC-SGF dynamics~\eqref{eq:SGF-dynamics}, and there exists an open
  neighborhood $\mathcal N_{\zstar}\subseteq\ZZ$ such that every SGF
  trajectory initialized in $\mathcal N_{\zstar}$ converges to
  $\zstar$. This neighborhood need not be contained in $\CC$.
\end{theorem}
\begin{proof}
  By Proposition~\ref{prop:CND-MFCQ} and Theorem~\ref{thm:SGF-CND-Lipschitz},
  there is a open ball $\mathcal U$ centered at $\zstar$, with compact closure
  $\overline{\mathcal{U}}$, on which the SGF-QP is strictly feasible, 
  $\mathcal G_\alpha$ is Lipschitz, and $\zstar$ is the only KKT point of
  problem~\eqref{eq:z-opt}. For each $i\in\until{k}$, define
  $\phi_i(z):=\tr(H_i^+(z)) =\sum_{j=1}^{m_i}\max\{\eig_j(H_i(z)),0\} = \langle
  \Pi_{\mathcal{H}_i^+(z), H_i(z)} \rangle$. Consider the locally Lipschitz Lyapunov
  function
  \begin{equation}\label{eq:penalty-Lyapunov}
    V_\epsilon(z):=J(z)-J(\zstar)+
    \frac{1}{\epsilon}\sum_{i=1}^k\phi_i(z).
  \end{equation}
  The previous mapping is not Fr\'{e}chet differentiable in
  general. Thus, we use its upper Dini directional derivative
  $D^+V_\epsilon(z;v) :=\limsup_{h\downarrow0}
  (V_\epsilon(z+hv)-V_\epsilon(z))/h$. Write
  $\Xi=\mathcal G_\alpha(z)$. A small computation can be used to show
  that the derivative of $\phi_i$ along the MC-SGF is
  \begin{align*}
    D^+\phi_i(z;\Xi)
    ={}&\big\langle \Pi_{\mathcal H_i^+(z)},
      \partial_zH_i(z)[\Xi]\big\rangle\\
    &+\tr\Big(
      \big[(U_i^0(z))^\intercal\partial_zH_i(z)[\Xi]
      U_i^0(z)\big]^+\Big).
  \end{align*}
  
  The second term is zero if $\mathcal H_i^0(z)=\{0\}$. Since the
  SGF-QP~\eqref{eq:SGF-2} constraint gives
  $\partial_zH_i(z)[\Xi]\preceq -\alpha H_i(z)$,
  we have
  $ (U_i^0(z))^\intercal \partial_zH_i(z)[\Xi]U_i^0(z) \preceq0$,
  where we have used $H_i(z)U_i^0(z)=0$. Thus, the positive
  semidefinite part inside $\tr$ vanishes. Further, applying again
  that $\partial_zH_i(z)[\Xi]\preceq -\alpha H_i(z) $ and the
  definition of $\phi_i$ yields
  \begin{equation*}
    D^+\phi_i(z;\Xi)
    \leq-\alpha\langle \Pi_{\mathcal H_i^+(z)},H_i(z)\rangle
    =-\alpha\phi_i(z).
  \end{equation*}

  Let $\Lambda(z)$ denote the SGF-QP multiplier mapping of $z$.
  Stationarity and complementarity imply $\Xi+\nabla J(z)+\sum_i\nabla
  H_i(z)^\intercal\Lambda_i(z)=0$ and
  $\langle\Lambda_i(z),\partial_zH_i(z)[\Xi]+\alpha H_i(z)\rangle=0$. Therefore, 
  \begin{equation*}
    \langle\nabla J(z),\Xi\rangle_\ZZ
    =-\|\Xi\|_\ZZ^2+
    \alpha\sum_{i=1}^k\langle\Lambda_i(z),H_i(z)\rangle.
  \end{equation*}
  As $H_i(z)\preceq H_i^+(z)$ and $\Lambda_i(z)\succeq0$,
  $\langle\Lambda_i(z),H_i(z)\rangle \leq\|\Lambda_i(z)\|_2\phi_i(z)$.
  Combining these inequalities yields
  \begin{equation}\label{eq:V-Dini-bound}
    D^+V_\epsilon(z;\Xi)
    \leq-\|\Xi\|_\ZZ^2+
    \alpha\sum_{i=1}^k\left(\|\Lambda_i(z)\|_2-
    \frac{1}{\epsilon}\right)\phi_i(z).
  \end{equation}

  We next show that the SGF-QP multipliers are uniformly bounded. By
  Proposition~\ref{prop:CND-MFCQ}, the CND at $\zstar$ implies the
  matrix MFCQ at $\zstar$ and the matrix EMFCQ hold in a neighborhood
  $\mathcal U$ of $\zstar$. Shrink $\mathcal U$ if necessary, so
  that the matrix EMFCQ holds on $\overline{\mathcal U}$.  Moreover,
  by the matrix MFCQ at $\zstar$, there exists a velocity
  $\widehat\Xi\in\ZZ$ and sufficiently small $c>0$ satisfying
  $\partial_zH_i(\zstar)[\widehat\Xi] +\alpha
  H_i(\zstar)\preceq-cI_{m_i}$, for every $i\in\until{k}$. Let
  $\Xi=\mathcal G_\alpha(z)$. Taking the inner product of the SGF-QP
  stationarity condition with $\widehat\Xi-\Xi$ and using
  complementarity yields $ c\sum_{i=1}^k\tr\Lambda_i(z) \leq
  \langle\Xi+\nabla J(z), \widehat\Xi-\Xi\rangle_\ZZ.  $ Besides, we
  have $\langle\Xi+\nabla J(z), \widehat\Xi-\Xi\rangle_\ZZ \leq
  \frac12\|\widehat\Xi+\nabla J(z)\|_\ZZ^2.$
  Since $\nabla J$ is continuous and $\overline{\mathcal U}$ is
  compact, the previous right-hand side is uniformly bounded in
  $z \in \overline{\mathcal U}$. As $\Lambda_i(z)\succeq0$, there
  exists $M>0$ such that
  $ \|\Lambda_i(z)\|_2 \leq\tr\Lambda_i(z)\leq M$ for every
  $z\in\overline{\mathcal U}$ and $i\in\until{k}$. Choosing
  $0<\epsilon<1/M$ in~\eqref{eq:V-Dini-bound}, we obtain
  \begin{equation*}
    D^+V_\epsilon(z;\mathcal G_\alpha(z))
    \leq-\|\mathcal G_\alpha(z)\|_\ZZ^2
    -\alpha\Big(\frac1\epsilon-M\Big)
    \sum_{i=1}^k\phi_i(z)\leq0.
  \end{equation*}

  It remains to verify local positive definiteness of the Lyapunov
  function. Since $J$ is continuously differentiable, it is locally
  Lipschitz near $\zstar$ with some constant $c_J>0$. As $\zstar$ is a
  local minimizer, for every $z$ sufficiently close to $\zstar$, we
  have $J(z)-J(\zstar)\geq -c_J\operatorname{dist}(z,\CC)$. Moreover,
  the CND implies matrix MFCQ, which is equivalent to Robinson's
  constraint qualification at $\zstar$ (cf. Lemma~\ref{lem:RCQ}).
  Thus, by~\cite[Theorem~2.87]{JFB-AS:13}, there exist $\kappa>0$ and
  a neighborhood $\mathcal N_{\zstar}$ such that
  $\operatorname{dist}(z,\CC) \leq\kappa\operatorname{dist}(H(z),\SSnsd)
  \leq\kappa\sum_{i=1}^k\phi_i(z)$. Consequently,
  \begin{equation*}
    V_\epsilon(z)\geq
    \left(\frac1\epsilon-c_J\kappa\right)
    \sum_{i=1}^k\phi_i(z),
  \end{equation*}
  which is nonnegative for sufficiently small $\epsilon>0$. Moreover,
  $\zstar$ is a strict local minimizer on $\CC$ by CND and the fact
  that it is isolated. 
  Taking $\epsilon$ sufficiently small that $1 / \epsilon >
  \max\{M,c_J\kappa\}$, we conclude that $V_\epsilon(z)>0$ for every
  nearby $z\ne \zstar$, whereas $V_\epsilon(\zstar)=0$, and the upper
  Dini derivative is strictly negative in a sufficiently small
  neighborhood except $\zstar$. A compact sublevel set of $V_\epsilon$
  contained in this neighborhood is then forward invariant, and the
  Lyapunov theorem yields local asymptotic stability. The sublevel set
  contains an open neighborhood of $\zstar$ in $\ZZ$, which allows
  initially infeasible points. 
\end{proof}

\begin{remark}\longthmtitle{SSOSC and SOSC}
  The \emph{critical cone} of a mean-covariance problem as
    in~\eqref{eq:z-opt} at a KKT point $\zstar$ is
  \[
    \criticalcone(\zstar):=
    \left\{
      d\in\ZZ\;\middle|\;
      \begin{array}{l}
        \partial_zH(\zstar)[d]
        \in\tangentcone{\SSnsd}{H(\zstar)},\\
        \langle\nabla J(\zstar),d\rangle_\ZZ=0
      \end{array}
    \right\}.
  \]
  Recall $\mathfrak{q}$ from~\eqref{eq:second-order-form}. The
  \emph{Second-Order Sufficient Condition (SOSC)} holds at $\zstar$ if
  $\sup_{\Lambda \in \MM(\zstar)} \mathfrak q(\zstar,\Lambda;d)>0$ for
  $d\in\criticalcone(\zstar) \setminus\{0\}$. 
  
  While the SOSC concerns critical directions, the regularity analysis
  of the KKT system requires considering directions in the affine hull
  of the critical cone. Since this affine hull is generally difficult
  to characterize explicitly, the approximated critical cone is
  constructed as the intersection of multiplier-dependent
  approximations, each containing the affine hull, leading the
  Definition~\ref{def:app-critical}. This provides a tractable outer
  approximation for establishing the stronger regularity conditions.
  See~\cite{DS:06-mor} for details.
  
  Since $\criticalcone(\zstar)\subseteq \widehat{\criticalcone}(\zstar)$, the
  SSOSC is generally stronger than the SOSC.%
  \oprocend
\end{remark}

We next strengthen the asymptotic stability result to local exponential
stability. To this end, we introduce strict complementarity 
following~\cite{DS:06-mor}.

\begin{definition}
  \longthmtitle{Strict Complementarity}
  \label{def:strict-complementary}
  Let $(\zstar,\Lambdastar)$ be a KKT pair of~\eqref{eq:z-opt}. The
  \emph{Strict Complementarity (SC)} holds at $(\zstar,\Lambdastar)$
  if $ \rank(H_i(\zstar)+ \Lambda_i^\star )=m_i $ for
  $i\in\until{k}$. \oprocend
\end{definition}

The CND and SC together ensure the differentiability of the SGF vector
field.
\begin{lemma}
  [Local differentiability of MC-SGF]
  \label{lem:SGF-differentiability}
  Suppose that $J$ and $H_i$, $i\in\until{k}$, are twice continuously Fr\'echet
  differentiable in a neighborhood of a KKT point $\zstar$. If the CND and SC
  hold at the KKT pair $(\zstar,\Lambdastar)$, then there exists an open
  neighborhood $\mathcal N_{\zstar}\subseteq\ZZ$ on which the mapping
  $z\mapsto(\mathcal G_\alpha(z),\Lambda(z))$ is uniquely defined and
  continuously Fr\'echet differentiable.
\end{lemma}
\begin{proof}
  By Theorem~\ref{thm:SGF-CND-Lipschitz}, the SGF-QP admits a locally
  Lipschitz continuous primal-dual solution mapping $z\mapsto(\mathcal
  G_\alpha(z),\Lambda(z))$ around $\zstar$. By SC, the matrices
  $\Lambda_i^\star +\alpha H_i(\zstar)$ are nonsingular for all
  $i\in\until{k}$. Hence, the projection of $\Lambda_i^\star +\alpha
  H_i(\zstar)$ onto $\symmatrixpsdf{m_i}$ is continuously Fr\'echet
  differentiable in a neighborhood of each $\Lambda_i^\star +\alpha
  H_i(\zstar)$ by~\cite[Proposition~2.1(a)]{DS:06-mor}. Since $J$ and
  $H_i$ are twice continuously Fr\'echet differentiable, the KKT
  residual $ R(\Xi,\Lambda;z) $; cf.~\eqref{eq:SGF-KKT-residual}, is
  continuously Fr\'echet differentiable near $(0,\Lambdastar;\zstar)$.
  As established in the proof of Theorem~\ref{thm:SGF-CND-Lipschitz},
  the CND implies the nonsingularity of $\partial_{(\Xi,\Lambda)}
  R(0,\Lambdastar;\zstar)$. Hence, applying the classical implicit
  function theorem to $R(\Xi,\Lambda;z)=0$ yields a locally unique,
  continuously Fr\'echet differentiable mapping
  $z\mapsto(\Xi(z),\Lambda(z))$. By the uniqueness of the SGF-QP
  primal optimizer, $\Xi(z)=\mathcal G_\alpha(z)$, which completes the
  proof. 
\end{proof}

We can now establish local exponential stability.
\begin{theorem}
  \longthmtitle{Local exponential stability}
  \label{thm:LICQ-stability}
  Let $(\zstar,\Lambdastar)$ be a KKT pair of~\eqref{eq:z-opt}, and
  suppose that $J$ and $H_i$, $i\in\until{k}$, are twice continuously
  Fr\'echet differentiable near $\zstar$. If the CND, SC, and SSOSC
  hold at $(\zstar,\Lambdastar)$, then $\zstar$ is an isolated strict
  local minimizer and a locally exponentially stable equilibrium of
  the SGF dynamics~\eqref{eq:SGF-dynamics}. The neighborhood need not
  be contained in $\CC$.
\end{theorem}
\begin{proof}
  Since the CND holds at $\zstar$, by Proposition~\ref{prop:CND-MFCQ},
  the KKT multiplier $\Lambdastar$ is unique and the matrix MFCQ holds
  at $\zstar$.  Therefore, by~\cite[Theorem~3.1]{DS:06-mor}, there
  exist $c>0$ and a neighborhood $\mathcal N_{\zstar}$ such that
  $ J(z)\geq J(\zstar)+c\|z-\zstar\|_\ZZ^2$ for
  $z\in\mathcal C\cap\mathcal N_{\zstar}$. Consequently, $\zstar$ is a
  strict local minimizer.  Moreover,
  by~\cite[Proposition~3.2]{DS:06-mor}, the CND and SSOSC imply that
  $(\zstar,\Lambdastar)$ is a locally unique KKT pair.  Together with
  the local boundedness of the KKT multipliers under the CND and the
  uniqueness of $\Lambdastar$, this implies that $\zstar$ is an
  isolated KKT point of problem~\eqref{eq:z-opt}. It remains to
  establish exponential stability.

  By Lemma~\ref{lem:SGF-differentiability}, the field $\mathcal
  G_\alpha$ is continuously Fr\'{e}chet differentiable near $\zstar$,
  $\mathcal G_\alpha(\zstar)=0$, and $DG_\alpha(\zstar)$ is a mapping
  between two finite Euclidean spaces, thus, the linear operator
  $D\mathcal G_\alpha(\zstar)$ admits (possibly complex) eigenvalues
  over the complexification $\ZZ_{\mathbb C}$\footnote{ The
  complexification $\ZZ_{\mathbb C} = \ZZ \oplus \mathrm{i} \ZZ$, is
  equipped with the Hermitian inner product $\langle
  a+\mathrm{i}b,c+\mathrm{i}d\rangle_{\ZZ_{\mathbb C}} =\langle
  a,c\rangle_\ZZ+\langle b,d\rangle_\ZZ +\mathrm{i}(\langle
  a,d\rangle_\ZZ-\langle b,c\rangle_\ZZ)$ for $a,b,c,d\in\ZZ$, and its
  norm is $\| a + \mathrm{i} b\|^2_{\ZZ_\mathbb{C}} = \|a \|^2_\ZZ +
  \| b \|^2_\ZZ \in \real_{\ge 0}$. Over $\ZZ_{\mathbb{C}}$, the
  complex-linear extension (or the complex linearization) of
  $D\mathcal G_\alpha(\zstar)$ is $D\mathcal G_\alpha(\zstar)[a +
  \mathrm{i}b] = D\mathcal G_\alpha(\zstar)[a] + \mathrm{i} D\mathcal
  G_\alpha(\zstar)[b]$. }. Let $\lambda\in\mathbb C$ be an eigenvalue
  of $D\mathcal G_\alpha(\zstar)$ with eigenvector $v\in\ZZ_{ \mathbb
  C }\setminus\{0\}$, that is, $D \mathcal{G}_\alpha(\zstar) [v] =
  \lambda v$.

  Also by Lemma~\ref{lem:SGF-differentiability}, there exists a
  continuously differentiable primal-dual solution mapping
  $z\mapsto(\mathcal G_\alpha(z),\Lambda(z))$ in a neighborhood of
  $\zstar$, satisfying the SGF-QP stationarity condition
  $ \mathcal G_\alpha(z)+\nabla J(z) +\sum_{i=1}^k \nabla
  H_i(z)^\intercal\Lambda_i(z)=0 $. Differentiating this equation at
  $\zstar$, and extending it via complex
  linearization along the eigenvector $v\in\ZZ_\mathbb C$ yields
  \begin{equation}\label{eq:LES-stationarity}
    \lambda v+
    \partial^2_{zz}L(\zstar,\Lambdastar)[v]
    +\sum_{i=1}^k
    \nabla H_i(\zstar)^\intercal
    D\Lambda_i(\zstar)[v]=0,
  \end{equation}
  where $L$ denote the Lagrangian of~\eqref{eq:z-opt}. Recall
  $F_i(\Xi;z)$ from~\eqref{eq:SGF-2}.
  One has $F_i(0;\zstar)=\alpha H_i(\zstar)$ and
  $DF_i(0;\zstar)[v]=(\lambda+\alpha) \partial_z H_i(\zstar)[v]$.
  Differentiating the complementarity
  $\langle\Lambda_i(\zstar),F_i(0;\zstar) \rangle=0 $ along $v$ gives
  \begin{equation}\label{eq:LES-complementarity}
    \alpha \langle 
      D \Lambda_i(\zstar)[v], H_i(\zstar) 
    \rangle_{\ZZ_\mathbb{C}}
    +(\lambda+\alpha) \langle 
      \Lambda_i^\star, \partial_z H_i(\zstar)[v] 
    \rangle_{\ZZ_\mathbb{C}}
    =0.
  \end{equation}
  Recall the orthogonal basis
  $U_i=[U_i^0(\zstar)\ U_i^-(\zstar)]$.
  By feasibility, complementarity, and SC, we have
  \[
    U_i^\intercal H_i(\zstar)U_i
    =\begin{bmatrix}
      0&0\\
      0&E_i
    \end{bmatrix},
    \qquad
    U_i^\intercal\Lambda_i^\star U_i
    =\begin{bmatrix}
      D_i&0\\
      0&0
    \end{bmatrix},
  \]
  where $D_i^\intercal = D_i\succ0$ is nonsingular and
  $E_i^\intercal=E_i\prec0$ is diagonal. 
  Let $B_i(v):=\partial_zH_i(\zstar)[v]$ and
  $\dot\Lambda_i(v):=D\Lambda_i(\zstar)[v]$, with block
  representations
  \begin{align*}
    U_i^\intercal B_i(v)U_i
    &:=\begin{bmatrix}
      B_{i,00}(v)&B_{i,0-}(v)\\
      B_{i,-0}(v)&B_{i,--}(v)
    \end{bmatrix},\\
    U_i^\intercal\dot\Lambda_i(v)U_i
    &:=\begin{bmatrix}
      \dot\Lambda_{i,00}(v)&\dot\Lambda_{i,0-}(v)\\
      \dot\Lambda_{i,-0}(v)&\dot\Lambda_{i,--}(v)
    \end{bmatrix}.
  \end{align*}
  Substituting these representations into
  \eqref{eq:LES-complementarity} and using the invertibility of $D_i$
  and $E_i$ yields
  \begin{equation}\label{eq:LES-block-relations}
    \begin{aligned}
      (\lambda+\alpha)B_{i,00}(v)&=0, \quad
      \dot\Lambda_{i,--}(v)=0,\\
      \dot\Lambda_{i,0-}(v)
      &=-\frac{\lambda+\alpha}{\alpha}
      D_iB_{i,0-}(v)E_i^{-1}.
    \end{aligned}
  \end{equation}
  Furthermore, under SC, the matrix $H_i(\zstar)+\Lambda_i^\star$ is
  nonsingular, and its positive eigenspace coincides with
  $\mathcal H_i^0(\zstar)$. Hence, by Definition~\ref{def:app-critical}
  and the uniqueness of the KKT multiplier under the CND, we obtain
  \begin{equation*}
    \widehat{\criticalcone}(\zstar)
    =\left\{
      d\in\ZZ\;\middle|\;
      (U_i^0(\zstar))^\intercal
      \partial_zH_i(\zstar)[d]
      U_i^0(\zstar)=0,\ \forall i
    \right\}.
  \end{equation*}
  If $\lambda = - \alpha$, then $\lambda<0$. If
  $\lambda \neq - \alpha$, from the first equality
  of~\eqref{eq:LES-block-relations}, we have $B_{i,00}(v)=0$ for every
  $i$, which implies that $v$ belongs to the complexification of
  $\widehat{\criticalcone}(\zstar)$. Define
  \begin{equation}\label{eq:LES-kappa}
    \kappa(v):=-2\sum_i\tr\bigl(
    D_iB_{i,0-}(v)E_i^{-1}
    B_{i,0-}(v)^* \bigr)\geq0.
  \end{equation}
  The inequality follows from $D_i\succ0$ and $E_i^{-1}\prec0$. 
  By~\eqref{eq:LES-block-relations} 
  {\small
  \begin{align*}
    \sum_i\langle B_i(v),\dot\Lambda_i(v)\rangle
    =2\sum_i\tr(B_{i,0-}(v)^*\dot\Lambda_{i,0-}(v))
    =\frac{\lambda+\alpha}{\alpha}\kappa(v).
  \end{align*}
  } Moreover, the Hermitian extension of the curvature-corrected
  second-order form to $\ZZ_\mathcal{\mathbb{C}}$ satisfies
  \begin{equation}\label{eq:curvature-new}
    \mathfrak q(\zstar,\Lambdastar;v)
    =\langle v,\partial_{zz}^2L(\zstar,\Lambdastar)[v]
   \rangle_{\ZZ_{\mathbb C}}+\kappa(v).
  \end{equation}
  Taking the Hermitian inner product of~\eqref{eq:LES-stationarity}
  with $v$ and using~\eqref{eq:curvature-new} gives
  \begin{equation}\label{eq:LES-eigen-identity}
    \lambda\big(\|v\|^2_{\ZZ_{ \mathbb C}}
    +\frac{\kappa(v)}{\alpha}\big)
    +\mathfrak{q}(\zstar,\Lambdastar;v)=0.
  \end{equation}
  Since $v$ belongs to the complexification of
  $\widehat{\criticalcone}(\zstar)$ (due to $B_{i,00}(v)=0$), write
  $v=a+\mathrm{i}b$, where $a,b\in\widehat{\criticalcone}(\zstar)$.
  As $\partial_{zz}^2L(\zstar,\Lambdastar)$ is self-adjoint, its
  complex-linear extension satisfies
  \begin{align*}
    &\langle v,\partial_{zz}^2L(\zstar,\Lambdastar)[v]
      \rangle_{\ZZ_{\mathbb C}}\\
    &\quad=
      \langle a,\partial_{zz}^2L(\zstar,\Lambdastar)[a]
      \rangle_\ZZ
      +
      \langle b,\partial_{zz}^2L(\zstar,\Lambdastar)[b]
      \rangle_\ZZ \in \real,
  \end{align*}
  as the imaginary cross terms cancel by symmetry.
  Similarly, since
  $B_{i,0-}(v)=B_{i,0-}(a)+\mathrm{i}B_{i,0-}(b)$
  and $D_i\succ0$, $E_i\prec0$, we have
  \begin{align*}
    \kappa(v)
    =2\sum_i\big\|
      D_i^{1/2}B_{i,0-}(v)(-E_i^{-1})^{1/2}
      \big\|^2
    =\kappa(a)+\kappa(b).
  \end{align*}
  Therefore, $\mathfrak{q}(\zstar,\Lambdastar;v)$ is a real value and
  \[
    \mathfrak{q}(\zstar,\Lambdastar;v)
    =
    \mathfrak{q}(\zstar,\Lambdastar;a)
    +
    \mathfrak{q}(\zstar,\Lambdastar;b)>0,
  \]
  where the strict inequality follows from the SSOSC.
    Thus~\eqref{eq:LES-eigen-identity} implies
  \begin{equation*}
   \lambda=-\frac{\mathfrak{q}(\zstar,\Lambdastar;v)}
    {\|v\|_{\ZZ_\mathbb C}^2+\kappa(v)/\alpha}<0,
  \end{equation*}
  and every eigenvalue
  of $D\mathcal G_\alpha(\zstar)$ is real and negative under the assumption
  of statement.
  Since
  $\ZZ$ is a finite-dimensional Hilbert space and $\mathcal G_\alpha$ is
  continuously Fr\'echet differentiable near $\zstar$ by
  Lemma~\ref{lem:SGF-differentiability}, the classical linearization theorem
  implies that $\zstar$ is a locally exponentially stable equilibrium.
\end{proof}

\section{Stochastic Realization of MC-SGF}
\label{sec:sde-realization}

The SGF developed in Section~\ref{sec:SGF} prescribes trajectories
directly in the mean--covariance space. We now show that every such
trajectory with a uniformly positive-definite covariance admits an
exact realization by an affine stochastic differential equation. This
construction only concerns the first two moments and does not require
the underlying state distribution to be Gaussian.

Let $z_t=(\mu_t,\Sigma_t)\in\real^n\times\symmatrices{n}$ be a be a continuously
differentiable solution of the SGF (as ensured when the assumptions of
Theorem~\ref{thm:SGF-CND-Lipschitz} hold along the trajectory),
and write
\begin{equation}
\label{eq:GF-CBF}
  \dot\mu_t=u_\mu(t),\qquad
  \dot\Sigma_t=u_\Sigma(t),
\end{equation}
where
\begin{align*}
  u_\mu(t)
  &=
  -\nabla_\mu J(z_t)
  -\sum_{i=0}^{k}
    \nabla_\mu H_i(z_t)^\intercal\Lambda_i(t),\\
  u_\Sigma(t)
  &=
  -\nabla_\Sigma J(z_t)
  -\sum_{i=0}^{k}
    \nabla_\Sigma H_i(z_t)^\intercal\Lambda_i(t).
\end{align*}
Here, in addition to the original constraints, we introduce
\begin{equation}
\label{eq:covariance-floor}
  H_0(z)=-\Sigma+\eta I_n\preceq0,
\end{equation}
for some $\eta>0$. Consequently, every safe SGF trajectory satisfies
$\Sigma_t\succeq\eta I_n$.

\subsection{Affine SDE Realization}

Let the affine stochastic differential equation
\begin{equation}
\label{eq:sde-realization}
  \diff X_t
  =
  \left[
    u_\mu(t)+G_t(X_t-\mu_t)
  \right]\diff t
  +\sigma_t\diff W_t,
\end{equation}
where $W_t$ is a standard $q$-dimensional Wiener process and
$\sigma_t\in\real^{n\times q}$ is a prescribed diffusion matrix. The
following result characterizes all feedback gains that realize the
moment flow~\eqref{eq:GF-CBF}.

\begin{theorem}
\label{thm:sde-realization}
\longthmtitle{Exact stochastic realization of the SGF} 
  Consider the SGF dynamics~\eqref{eq:GF-CBF}. Let $\sigma_t$ be
  measurable and locally square integrable matrix, and let
  $S_t\in\real^{n\times n}$ be any locally integrable skew-symmetric
  matrix; i.e., $ S_t=-S_t^\intercal $. Define the gain
\begin{equation}
\label{eq:sde-gain}
  G_t
  =
  \left[
    \frac{1}{2}
    \left(
      u_\Sigma(t)-\sigma_t\sigma_t^\intercal
    \right)
    +S_t
  \right]\Sigma_t^{-1}.
\end{equation}
If $X_0$ is independent of $W_t$, has  finite second moments, and
satisfies $ \mathbb{E}[X_0]=\mu_0$,
$\operatorname{Cov}(X_0)=\Sigma_0$, then~\eqref{eq:sde-realization}
admits a unique strong solution and
\begin{equation}
\label{eq:moment-tracking}
  \mathbb{E}[X_t]=\mu_t,
  \qquad
  \operatorname{Cov}(X_t)=\Sigma_t,
\end{equation}
for $t\geq0$ almost everywhere. Conversely, every affine feedback gain
$G_t$ for which \eqref{eq:sde-realization}
satisfies~\eqref{eq:moment-tracking} can be written in the
form~\eqref{eq:sde-gain} for some skew-symmetric matrix $S_t$.
\end{theorem}

\begin{proof}
  Let $m_t=\mathbb{E}[X_t]$. Taking expectations
  in~\eqref{eq:sde-realization}
\begin{equation*}
  \dot m_t
  =
  u_\mu(t)+G_t(m_t-\mu_t).
\end{equation*}
Since $\dot\mu_t=u_\mu(t)$ and $m_0=\mu_0$, the uniqueness of the
linear differential equation yields $m_t=\mu_t$.

Define the centered process $\widetilde X_t=X_t-\mu_t$. It satisfies
\begin{equation*}
  \diff\widetilde X_t
  =
  G_t\widetilde X_t\,\diff t+\sigma_t\diff W_t.
\end{equation*}
It\^{o}'s formula therefore yields, for almost every $t \ge 0$,
\begin{equation*}
  \frac{\diff}{\diff t}\operatorname{Cov}(X_t)
  =
  G_t\operatorname{Cov}(X_t)
  +
  \operatorname{Cov}(X_t)G_t^\intercal
  +
  \sigma_t\sigma_t^\intercal.
\end{equation*}
Substituting~\eqref{eq:sde-gain} into the right-hand side and using
$S_t+S_t^\intercal=0$ yields
\[
  G_t\Sigma_t+\Sigma_tG_t^\intercal
  +\sigma_t\sigma_t^\intercal
  =
  u_\Sigma(t)
  =
  \dot\Sigma_t.
\]
Since the initial covariances coincide, uniqueness of the covariance
dynamics proves~\eqref{eq:moment-tracking}.

For the converse, define $ Q_t=u_\Sigma(t)-\sigma_t\sigma_t^\intercal$
and $ M_t=G_t\Sigma_t$. Exact covariance tracking requires
$M_t+M_t^\intercal=Q_t$. Because $Q_t$ is symmetric, this equality
holds if and only if $ M_t=\frac{1}{2}Q_t+S_t $ for some
$S_t=-S_t^\intercal$. Since $\Sigma_t$ is invertible, multiplication
by $\Sigma_t^{-1}$ gives~\eqref{eq:sde-gain}.
\end{proof}

\begin{remark}[Distribution-free realization]
  \label{rem:distribution-free-realization}
  Theorem~\ref{thm:sde-realization} applies to every initial
  distribution with finite mean and covariance. In fact, let
  $\Phi(t,s)$ denote the state-transition matrix generated by
  $G_t$. The solution of~\eqref{eq:sde-realization} can be written as
\begin{equation*}
  X_t
  =
  \mu_t
  +
  \Phi(t,0)(X_0-\mu_0)
  +
  \int_0^t\Phi(t,s)\sigma_s\diff W_s.
\end{equation*}
Thus, If $X_0$ is Gaussian, then $X_t$ remains Gaussian. Otherwise,
the state distribution is generally non-Gaussian, but its first two
moments track the SGF exactly.  \oprocend
\end{remark}

The skew-symmetric matrix $S_t$ provides an additional degree of
freedom that does not affect the prescribed moment dynamics. It may
therefore be leveraged to impose additional properties of the
sample-level drift.  The following provides a canonical example.

\begin{proposition}
\label{prop:minimum-energy-realization}
\longthmtitle{Minimum-energy realization}
For fixed $\Sigma_t\succ0$, $u_\Sigma(t)$, and $\sigma_t$, consider all
gain matrices satisfying
$
  G_t\Sigma_t+\Sigma_tG_t^\intercal
  =
  u_\Sigma(t)-\sigma_t\sigma_t^\intercal.
$
The problem
\begin{equation}
\label{eq:minimum-energy-gain}
  \min_{G_t}\;
  \operatorname{tr}
  \left(
    G_t\Sigma_tG_t^\intercal
  \right)
\end{equation}
has a unique solution. It is the symmetric matrix $G_t=G_t^\intercal$
satisfying the Sylvester equation
\begin{equation}
\label{eq:symmetric-gain}
  G_t\Sigma_t+\Sigma_tG_t
  =
  u_\Sigma(t)-\sigma_t\sigma_t^\intercal.
\end{equation}
\end{proposition}

\begin{proof}
  Since $\Sigma_t\succ0$, the objective in~\eqref{eq:minimum-energy-gain} is
  strictly convex in $G_t$. Moreover, every feasible variation satisfies $\Delta
  G_t \Sigma_t + \Sigma_t \Delta G_t^\intercal = 0$, from where it can be
  written as $\Delta G_t=\Omega\Sigma_t^{-1}$ for some skew-symmetric matrix
  $\Omega$. The directional derivative of the objective along such a variation
  is $ D(\tr(G_t \Sigma_t G_t^\intercal))[\Delta G_t] = 2\operatorname{tr}
  (\Delta G_t\Sigma_tG_t^\intercal) =2\operatorname{tr}(\Omega G_t^\intercal)$.
  This expression vanishes for every skew-symmetric $\Omega$ if and only if
  $G_t$ is symmetric. The result then follows from strict convexity and the
  uniqueness of the solution to~\eqref{eq:symmetric-gain}. Note that the
  corresponding skew-symmetric matrix in~\eqref{eq:sde-gain} is $
  S_t=\frac12(G_t\Sigma_t-\Sigma_tG_t)$, which vanishes if and only if $G_t$
  commutes with $\Sigma_t$.
\end{proof}

\subsection{Realizability at Singular Covariances}
The covariance lower bound~\eqref{eq:covariance-floor} is not merely
introduced to ensure that $\Sigma_t^{-1}$ is well defined. Without strict
positive definiteness, an arbitrary covariance velocity need not
admit an affine SDE realization as shown below.

\begin{proposition}
\label{prop:singular-covariance-realization}
Let $\Sigma\in\symmatrixpsdf{n}$, let
$U\in\symmatrices{n}$ be a prescribed covariance velocity, and let
$\sigma\in\real^{n\times q}$. Let $N$ be a matrix whose columns form
an orthonormal basis of $\ker\Sigma$. Then, there exists
$G\in\real^{n\times n}$ satisfying
\begin{equation}
\label{eq:singular-matching}
  G\Sigma+\Sigma G^\intercal
  =
  U-\sigma\sigma^\intercal
\end{equation}
if and only if
\begin{equation}
\label{eq:kernel-compatibility}
  N^\intercal
  \left(
    U-\sigma\sigma^\intercal
  \right)N
  =
  0.
\end{equation}
\end{proposition}

\begin{proof}
  Necessity follows by multiplying \eqref{eq:singular-matching} by
  $N^\intercal$ from the left and by $N$ from the right, since
  $\Sigma N=0$.

To prove sufficiency, let $R$ complete $N$ to an orthogonal basis and
write the decomposition
\[
  \begin{bmatrix}R&N\end{bmatrix}^\intercal
  \Sigma
  \begin{bmatrix}R&N\end{bmatrix}
  =
  \begin{bmatrix}
    \Sigma_r&0\\
    0&0
  \end{bmatrix},
  \qquad
  \Sigma_r\succ0.
\]
Let $Q=U-\sigma\sigma^\intercal$ and partition it with proper
dimensions as
\[
  \begin{bmatrix}R&N\end{bmatrix}^\intercal
  Q
  \begin{bmatrix}R&N\end{bmatrix}
  =
  \begin{bmatrix}
    Q_{11}&Q_{12}\\
    Q_{12}^\intercal&Q_{22}
  \end{bmatrix}.
\]
Condition~\eqref{eq:kernel-compatibility} gives $Q_{22}=0$. Hence,
in the same coordinates, the choice
\[
  \widetilde G
  =
  \begin{bmatrix}
    \frac{1}{2}Q_{11}\Sigma_r^{-1}&0\\
    Q_{12}^\intercal\Sigma_r^{-1}&0
  \end{bmatrix}
\]
satisfies
\[
  \widetilde G
  \begin{bmatrix}\Sigma_r&0\\0&0\end{bmatrix}
  +
  \begin{bmatrix}\Sigma_r&0\\0&0\end{bmatrix}
  \widetilde G^\intercal
  =
  \begin{bmatrix}
    Q_{11}&Q_{12}\\
    Q_{12}^\intercal&0
  \end{bmatrix}.
\]
Transforming $\widetilde G$ to the original coordinates proves the
result.
\end{proof}

Proposition~\ref{prop:singular-covariance-realization} shows that a
covariance trajectory reaching the boundary of $\symmatrixpsdf{n}$
must satisfy the additional compatibility
condition~\eqref{eq:kernel-compatibility}. Enforcing
$\Sigma_t\succeq\eta I_n$ removes this restriction and guarantees that
every covariance velocity generated by the SGF can be realized.

\section{Numerical Examples}
\label{sec:numerical-examples}
We illustrate the proposed MC-SGF with three examples.  The first is a
low-dimensional Gaussian benchmark with a nonlinear semidefinite
constraint.  The second is a two-dimensional distributionally robust
optimization (DRO) addressing a swarm control problem.  The third is a
32-bus stochastic economic--emission dispatch problem.

\subsection{Gaussian Program with a SDP Constraint} 
\label{exp:Gaussian-SDP}
\begin{figure}[htbp]
  \centering
  \includegraphics[width=0.9\columnwidth]
    {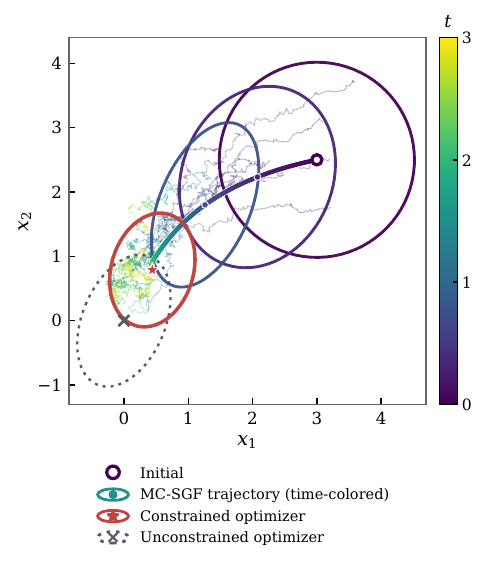} \caption{\small Sampled stochastic
  trajectories and mean--covariance evolution of the Gaussian MC-SGF in
  Subsection~\ref{exp:Gaussian-SDP}. The time-colored ellipses represent $90\%$
  Gaussian probability contours, centered at the corresponding means. The thin,
  transparent curves represent individual SDE sample paths. The red ellipse and
  star indicate the constrained optimizer, while the dotted gray ellipse and
  cross indicate the infeasible unconstrained optimizer.}
  \label{fig:gaussian-trajectories}
\end{figure}

\begin{figure}[htbp]
  \centering
  \includegraphics[width=0.95\columnwidth]
    {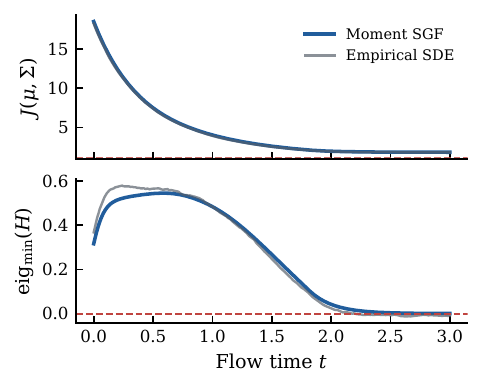} \caption{\small Objective
  convergence and semidefinite-constraint satisfaction for the Gaussian example
  in Subsection~\ref{exp:Gaussian-SDP}. The dashed line marks the unconstrained
  minimum objective value, which is unattainable within the feasible set. The
  nonnegative minimum eigenvalue $\mathrm{eig}_{\min}(H(\mu(t),\Sigma(t)))$
  confirms satisfaction of the matrix constraint.}
  \label{fig:gaussian-convergence}
\end{figure}

Consider following stochastic optimization over Gaussian distributions
\begin{equation*}
  \begin{aligned}
    \min_{\rho \in \NN(\real^n)}\quad
      & \mathbb{E}_{\rho}[X^\intercal QX]
        +2\gamma\int_{\real^n}\rho(x)\log\rho(x)\diff x \\
    \mathrm{s.t.}\quad
      & \mathbb{E}_{\rho}[(X-x_c)(X-x_c)^\intercal]
        \preceq \Sigma_c .
  \end{aligned}
\end{equation*}
The integral in the objective is the negative differential entropy.
Writing $X\sim\NN(\mu,\Sigma)$ gives the equivalent mean--covariance
program
\begin{equation*}
  \begin{aligned}
    \min_{\mu,\Sigma}\quad
      & \mu^\intercal Q\mu+\tr(Q\Sigma)-\gamma\log\det(\Sigma) \\
    \mathrm{s.t.}\quad
      & H(\mu,\Sigma):=
        \begin{bmatrix}
          \Sigma_c-\Sigma & \mu-x_c\\
          (\mu-x_c)^\intercal & 1
        \end{bmatrix}\succeq0, \\
      & \Sigma\succeq\eta I .
  \end{aligned}
\end{equation*}
The equivalence of the first constraint follows from the Schur complement, while
the additional covariance lower bound ensures positive definiteness for the
stochastic realization in Section~\ref{sec:sde-realization}. We set
\begin{equation*}
  Q=\begin{bmatrix}2&-0.5\\-0.5&1\end{bmatrix},\quad
  \Sigma_c=\begin{bmatrix}3&1.5\\1.5&2\end{bmatrix},\quad
  x_c=\begin{bmatrix}2\\2\end{bmatrix},
\end{equation*}
$\gamma=0.2$, $\eta=10^{-6}$, $\mu_0=[3,3]^\intercal$, and
$\Sigma_0=0.5I$. The unconstrained objective is strictly convex and admits
the unique minimizer
\begin{equation*}
  \subscr{\mu}{unc}=0,\qquad
  \subscr{\Sigma}{unc}=\gamma Q^{-1}
  =\frac{1}{35}
    \begin{bmatrix}4&2\\2&8\end{bmatrix}.
\end{equation*}
However, this point violates the first matrix constraint,
since
\begin{equation*}
  \Sigma_c-\subscr{\Sigma}{unc}-x_cx_c^\intercal
  =\begin{bmatrix}
    -39/35 & -179/70\\
    -179/70 & -78/35
  \end{bmatrix}
  \not\succeq0.
\end{equation*}
Consequently, the MC-SGF converges toward the constrained optimizer
rather than the unconstrained minimum. Note that $x_c$ and $\Sigma_c$
specify a matrix-valued upper bound on the second moment about $x_c$,
rather than prescribing the mean and covariance of the optimal
Gaussian distribution. Figure~\ref{fig:gaussian-trajectories}
illustrates the mean--covariance evolution and its affine SDE
realization. The time-colored ellipses represent the evolving $90\%$
Gaussian probability contours, centered at the corresponding means,
while the sampled trajectories illustrate the associated stochastic
dynamics. The red ellipse and star represent the constrained
optimizer, whereas the dotted ellipse and cross represent the
unconstrained optimizer. Figure~\ref{fig:gaussian-convergence} reports
the objective value and the minimum eigenvalue of
$H(\mu(t),\Sigma(t))$. The latter remains nonnegative, confirming the
anytime satisfaction of the matrix constraint. 

\newcommand{\ActCov}{\supscr{\Sigma_t}{act}} %
\newcommand{\OutAppCov}{\overline{\Sigma} } %
\newcommand{\MBUBAmbSet}{\mathcal{A}} %

\subsection{Distributionally Robust Swarm Stabilization}
\label{exp:swarm-dro}
We consider a planar swarm consisting of $N$ agents, each following
fully actuated dynamics subject to unknown additive stochastic
disturbances.  In this section, we show how to make use of the MC-SGF
to derive a controller that allows the swarm reach a target
distribution while avoiding obstacle constraints. All agents employ
the same feedback controller, while their initial positions and Wiener
disturbances are independently sampled.

To describe the swarm in mean--covariance coordinates, let
$X_t\in\real^2$ denote the position of a representative agent, whose
dynamics satisfy
\begin{equation}\label{eq:swarm-disturbed-sde}
  \diff X_t=u_t(X_t)\diff t+\sigma_t\diff W_t,
  \qquad 0\preceq\sigma_t\sigma_t^\intercal\preceq\bar D,
\end{equation}
where $W_t$ is a standard Wiener process and $\bar D\succeq0$ is
known. Thus, the unknown diffusion covariance rate belongs to
$\mathcal D:=\setdef{D \in \SS}{0\preceq D\preceq\bar D}$ at each time. Unlike
the prescribed diffusion in Section~\ref{sec:sde-realization},
$\sigma_t$ here may vary with time and is not available to the
controller; only its covariance-rate bound is known. In particular,
the covariance of $X_t$ cannot  generally be propagated exactly from
its initial value. Instead, we aim to find a conservative controller
to achieve a deterministic mean $\mu_t$ and a positive-definite
covariance envelope $\OutAppCov_t$ that
\begin{equation}\label{eq:swarm-envelope-property}
  \mathbb E[X_t]=\mu_t,\qquad
  \Sigma_t:=\Cov(X_t)\preceq \OutAppCov _t
\end{equation}
for every admissible disturbance at every $t \ge 0$. Following the
velocity notation of Section~\ref{sec:sde-realization}, let $u_\mu(t)$
and $u_\Sigma(t)$ denote the velocities of $\mu_t$ and $\Sigma_t$,
respectively. We implement the affine
feedback controller with the covariance envelope by gain $G_t$ from
equation~\eqref{eq:sde-gain} but with $\OutAppCov_t$ as follows
\begin{equation}\label{eq:swarm-robust-feedback}
  \begin{aligned}
    u_t(x)=u_\mu(t)+G_t(x-\mu_t), \quad
    G_t=\frac12(u_\Sigma(t)-\bar D)\OutAppCov _t^{-1}.
  \end{aligned}
\end{equation}
For the actual covariance, It\^o's formula gives
$
  \dot\Sigma_t
  =G_t\Sigma_t+\Sigma_t G_t^\intercal
   +\mathbb E[\sigma_t\sigma_t^\intercal].
$
Consequently, $\Delta_t:=\OutAppCov _t-\Sigma_t$ satisfies
$
    \dot\Delta_t=G_t\Delta_t+\Delta_tG_t^\intercal
    +\bar D-\mathbb E[\sigma_t\sigma_t^\intercal].
$
Since the last term is positive semidefinite, we have
$\Delta_t\succeq0$ whenever $\Sigma_0\preceq \OutAppCov_0$. As a
result, this feedback controller is able to achieve
\eqref{eq:swarm-envelope-property} in continuous time without
observing $\sigma_t$.
With this envelope of the covariance, at each time $t$, we define the
following moment-based ambiguity set
\begin{equation}\label{eq:swarm-envelope-ambiguity}
  \MBUBAmbSet(\mu_t,\OutAppCov _t) := 
  \Bigsetdef{\rho\in\PP_2(\real^2)}{
  \begin{array}{ll}
    \mathbb{E}^\rho[X] = \mu_t, \\
    \Cov^\rho(X)\preceq \OutAppCov _t
  \end{array}
  }.
\end{equation}
For any admissible process $\sigma_t$, the law of $X_t$ belongs to
$\MBUBAmbSet(\mu_t,\OutAppCov_t)$
by~\eqref{eq:swarm-envelope-property}. 

Now we construct distributionally robust constraints with respect to this
ambiguity set. Define the workspace as the zonotope $\mathcal W= c+M_{\mathcal
P}[-1,1]^3= \setdef{x}{a_k^\intercal x\le b_k, \ k=1,\ldots,6}$, where
$M_\mathcal{P} \in \real^{2 \times 3}$ is a constant matrix.  In this
environment, define the circular obstacles $\mathcal O_j=\setdef{x}{\|x-o_j\|\le
r_j}$, $j=1,2$, where $r_j$ is a constant to construct a conservative buffer,
and $o_j$ is the center of the circle. 
  At every time, for simplicity of the computation, we impose the individual
robust chance constraints
\begin{equation}\label{eq:swarm-envelope-chance}
  \begin{aligned}
  \sup_{\rho\in\mathcal A(\mu_t,\OutAppCov _t)}
     \mathbb P^\rho(a_k^\intercal X>b_k)&\le\epsilon_k,
     &&k=1,\ldots,6,\\
  \sup_{\rho\in\mathcal A(\mu_t,\OutAppCov _t)}
     \mathbb P^\rho(X\in\mathcal O_j)&\le\delta_j,
     &&j=1,2,
  \end{aligned}
\end{equation}
where $\epsilon_k$ and $\delta_j$ for $k$ and $j$ are the tolerant
rates, generally less than 50\%. Note that these constraints will be
imposed to hold at each time step along the evolution of
$X$. %

We next derive a conservative mean--covariance representation of the
individual distributionally robust chance constraints
in~\eqref{eq:swarm-envelope-chance}. To this end, define
$ m_k(\mu):=b_k-a_k^\intercal\mu$, and
$ d_j(\mu):=\|\mu-o_j\|-r_j, $   which
represent the distances from the mean to the corresponding zonotope
face and circular obstacle, respectively.  We first consider the
zonotope constraints and then the circular obstacles. For
$m_k(\mu)>0$, Cantelli's inequality\footnote{For a zero-mean scalar
  random variable $X$ with variance $s$, the Cantelli inequality is
  $\Prob(X \ge d) \le s/(s + d^2)$.}  and
$\Cov^\rho(X)\preceq \OutAppCov $ give
\begin{equation*}
 \sup_{\rho\in\mathcal A(\mu,\OutAppCov )}
  \mathbb P^\rho(a_k^\intercal X>b_k)
 \le \frac{a_k^\intercal\OutAppCov a_k}
 {a_k^\intercal\OutAppCov a_k+m_k(\mu)^2}.
\end{equation*}
Thus, the individual face constraint is ensured by
\begin{equation}\label{eq:swarm-polytope-cbf}
  h_k(\mu,\OutAppCov ):=
  a_k^\intercal\OutAppCov a_k
  -\frac{\epsilon_k}{1-\epsilon_k}m_k(\mu)^2\le0,
\end{equation}
for $k\in\until{6}.$ For $d_j(\mu)>0$, let
$n_j(\mu):=(\mu-o_j)/\|\mu-o_j\|$. If $X\in\mathcal O_j$, then
$n_j(\mu)^\intercal(X-\mu)\le-d_j(\mu)$. Therefore,
\begin{equation*}
  \begin{aligned}
  \sup_{\rho\in\mathcal A(\mu,\OutAppCov )}
   \mathbb P^\rho(X\in\mathcal O_j)
  &\le   \sup_{\rho\in\mathcal A(\mu,\OutAppCov )} \frac{n_j(\mu)^\intercal \Sigma  n_j(\mu)}
              {n_j(\mu)^\intercal \Sigma n_j(\mu)+d_j(\mu)^2}. %
  \end{aligned}
\end{equation*}
  We then use the conservative nonlinear
  matrix inequality
\begin{equation}\label{eq:swarm-obstacle-cbf}
  H_j(\mu,\OutAppCov )=
  \OutAppCov -\frac{\delta_j}{1-\delta_j}d_j(\mu)^2I_2
  \preceq0, \quad j \in \{1,2\}.
\end{equation}
which is sufficient for the obstacle constraint in
\eqref{eq:swarm-envelope-chance}. 
We also impose $m_k(\mu)\ge0$, $d_j(\mu)\ge0$, together with
\begin{equation}\label{eq:swarm-envelope-bounds}
  H_0(\mu, \OutAppCov) = \OutAppCov \succeq \subscr{\sigma}{min}I_2,
\end{equation}
to ensure the gain controller is well defined.  Consequently, the
distributionally robust requirements enter the SGF only through the
designed envelope $(\mu,\OutAppCov)$, rather than the unknown actual
covariance $\Sigma_t$.

Our aim is to steer the swarm to a distribution with desired mean and covariance
envelope, $(\subscr{\mu}{d},\subscr{\Sigma}{d})$, which can be modeled to
minimiz the squared Gelbrich distance
\begin{equation}\label{eq:swarm-gelbrich-objective}
  \begin{aligned}
  J(\mu,\OutAppCov )=\frac12 \big[\|\mu-\subscr{\mu}{d}\|^2+\tr(\OutAppCov +\subscr{\Sigma}{d}
    -2(\subscr{\Sigma}{ d}^{\frac12}\OutAppCov \subscr{\Sigma}{d}^{\frac12})^{\frac12})\big].
  \end{aligned}
\end{equation}
The Gelbrich expression equals the squared $2$-Wasserstein distance
for Gaussian distribution; see~\cite{MG-90}. The mean-covariance
optimization problem can then be constructed with the
objective~\eqref{eq:swarm-gelbrich-objective} subject to
the constraints~\eqref{eq:swarm-polytope-cbf}--\eqref{eq:swarm-envelope-bounds}.

We present a numerical implementation where the parameters for the
constraints are chosen to be
\begin{equation*}
  \begin{gathered}
  c=(-0.6,0)^\intercal,\quad
  M_{\mathcal P}=\begin{bmatrix}1.90&0.85&0.85\\0&1.175&-1.175\end{bmatrix},\\
  o_1=(0.70,0.78)^\intercal,\quad r_1=0.28,\\
  o_2=(1.20,-0.50)^\intercal,\quad r_2=0.70.
  \end{gathered}
\end{equation*}
Initially, the positions of the $N$ agents are independently sampled from the
uniform distribution on the square $\mu_0+[-0.25,0.25]^2$, where
$\mu_0=(-1.8,-0.70)^\intercal$. Accordingly, the initial population covariance
and its envelope are $\Sigma_0=\OutAppCov_0=I_2/48$. The target mean--covariance
pair and the noise bound are set as
\begin{equation*}
  \subscr{\mu}{d}=(2.30,-0.30)^\intercal,\qquad
  \subscr{\Sigma}{d}=0.5*I_2,\qquad \bar D=0.01*I_2.
\end{equation*}
We use $\epsilon_k=\delta_j=0.01$, $\alpha=6$, and
$\subscr{\sigma}{min}=10^{-4}$. 
The time is
discretized with $\Delta t=0.04$.

To illustrate the stochastic behavior of the swarm, we randomly pick the
covariance of the additive disturbance, $\Delta t \sigma_t \sigma_t^\intercal$
bounded by $\Delta t \bar{D}$, then generate the noise for each agent with a
Gaussian distribution $\mathcal{N}(0, \Delta t \sigma_t \sigma_t^\intercal)$, at
each discretized time step. We simulate a swarm of $N=900$ agents, all governed
by the same feedback law~\eqref{eq:swarm-robust-feedback}. The distribution of
the swarm bounded by designed mean-covariance envelope, which is computed
without knowledge of the realized disturbance covariance.

At $T=6$, the computed envelope state is
\begin{equation*}
  \mu(T)\approx\begin{bmatrix}2.3080\\-0.2146\end{bmatrix},\qquad
  \OutAppCov (T)\approx\begin{bmatrix}
   0.001939&0.000039\\0.000039&0.001964
  \end{bmatrix}.
\end{equation*}
The Gelbrich objective decreases from $8.80171$ to $0.443162$; the largest
normalized constraint residual remains below $-1.5\times10^{-9}$ at the recorded
moment states. We terminate the safe-flow at $T=6$, but this is not yet an
equilibrium. Continuing the moment flow and solving the constrained stationarity
equations independently yields the candidate
\begin{equation*}
  \mu^\star\approx\begin{bmatrix}2.310761\\-0.245943\end{bmatrix},
  \quad
  \OutAppCov ^\star\approx\begin{bmatrix}
   0.00180820&0.00010303\\0.00010303&0.00187609
  \end{bmatrix},
\end{equation*}
with $J(\mu^\star,\OutAppCov ^\star)\approx0.442689$. The lower-right
zonotope face and lower circular obstacle are active at this candidate
constrained equilibrium. Thus, the flow approaches a safe envelope
rather than the unattainable nominal covariance
$\subscr{\Sigma}{d}=0.5*I_2$.

\begin{figure}[htbp]
  \centering
  \includegraphics[width=\columnwidth]
    {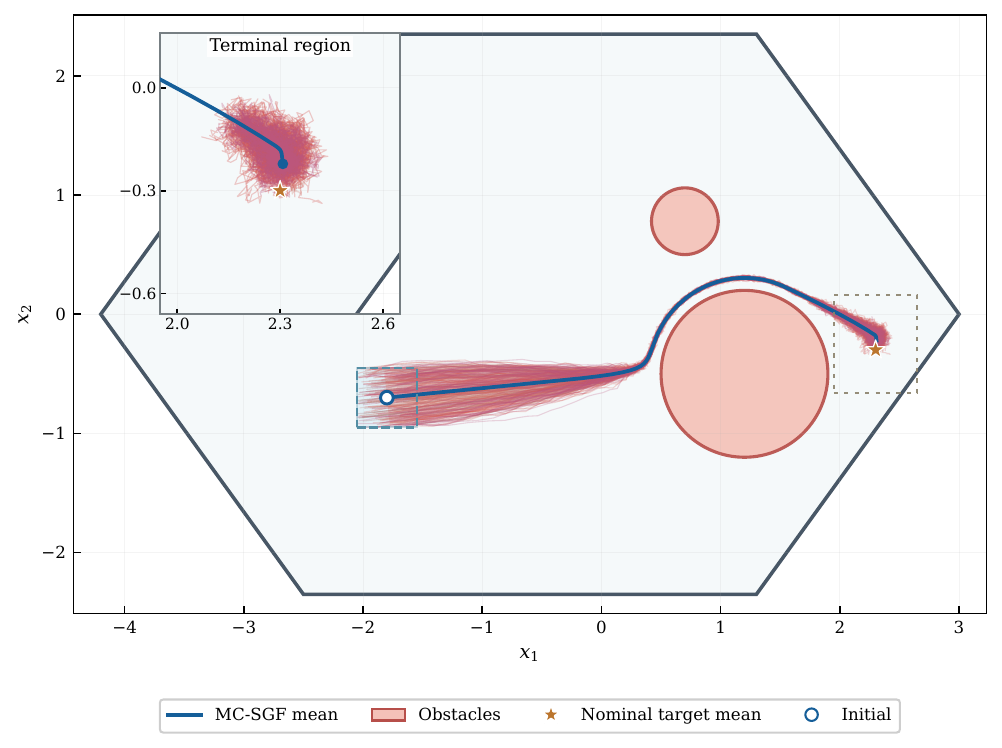} \caption{\small Trajectories of the
    stochastic swarm under the robust-envelope MC-SGF in a zonotopic workspace
    with two circular obstacles. The mean trajectory is calculated empirically
    with $900$ agents simulation.  The enlarged upper-left inset shows the
    terminal region at $T = 6$ near the nominal target mean.  }
  \label{fig:swarm-trajectories}
\end{figure}

\begin{figure}[htbp]
  \centering
  \includegraphics[width=\columnwidth]
    {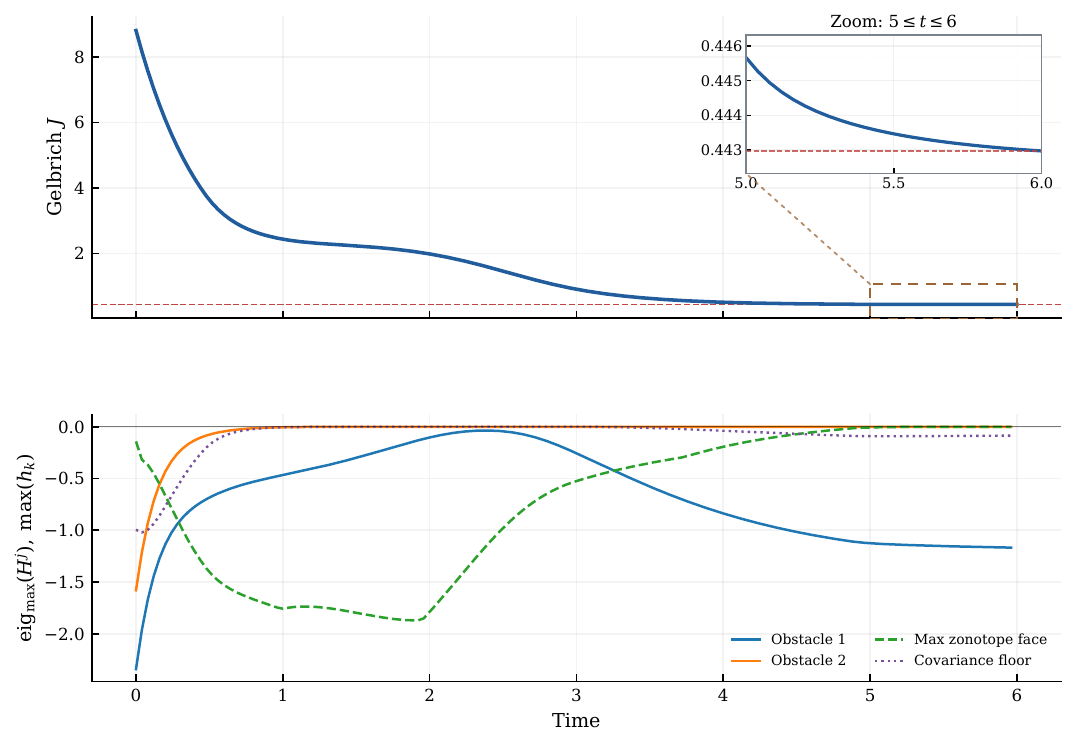}
  \caption{\small
  Numerical evolution of the envelope-based MC-SGF.
  The upper panel shows the Gelbrich objective,
  with an inset magnifying $t\in[5,6]$.
  The lower panel reports the maximum normalized
  constraint residual, including the covariance
  lower-bound constraint. Its nonpositive values
  indicate numerical feasibility of the
  mean--covariance envelope trajectory.
  }
  \label{fig:swarm-convergence}
\end{figure}

Figure~\ref{fig:swarm-trajectories} illustrates the evolution of the swarm with
noises. For visualization, we display $80$ selected agent trajectories.
The sampled agent trajectories demonstrate how the swarm passes between the
circular obstacles while following the common MC-SGF mean trajectory. The
upper-left inset provides a magnified view of the terminal region near the
nominal target mean.  Figure~\ref{fig:swarm-convergence} shows the decrease of
the Gelbrich objective, with an inset for $t\in[5,6]$, and the maximum
constraint residual. The nonpositive residual indicates numerical satisfaction
of the envelope-based constraints throughout the simulation.

\subsection{Large-Scale Stochastic Economic--Emission Dispatch}
We next consider a static, single-period stochastic dispatch problem based on
the Baran--Wu radial distribution feeder~\cite{MEB-FFW:89}, using the network
topology and line parameters provided in MATPOWER's \texttt{case33bw}. The test
system contains 33 buses: bus~1 is the slack bus, while buses $2,\ldots,33$ are
the 32 non-slack buses. Accordingly, we refer to it as a 32-non-slack-bus test
case.  For the present stochastic-dispatch experiment, a controllable resource
is modeled at each non-slack bus.  Let $p_i^0$ denote its deterministic
day-ahead setpoint and let $U_i$ denote its random real-time redispatch relative
to that setpoint.  The realized setpoint is therefore $P=p^0+U$.  We assume
$U\sim\NN(\mu,\Sigma)$ and directly optimize its mean $\mu\in\real^{32}$ and
covariance $\Sigma\in\symmatrixpsdf{32}$.  Let $F\in\{0,1\}^{32\times32}$ be the
branch-to-bus path matrix associated with the 32 normally closed branches of the
radial feeder: $F_{\ell i}=1$ if branch $\ell$ lies on the unique path from the
slack bus to non-slack bus $i+1$, and $F_{\ell i}=0$ otherwise.  Given the
corresponding branch-resistance vector $r\in\real_{>0}^{32}$, define, up to the
adopted sign convention and per-unit normalization, $A :=
-F^\intercal\diag{r}F$. The matrix $F$ describes the feeder topology, whereas
$A$ is the LinDistFlow voltage-sensitivity matrix; in particular, $A$ is neither
an adjacency matrix nor a dynamical-system matrix.  It maps the nodal
active-power redispatch to the linearized voltage-deviation vector $\Delta V$s,
so that $\Delta V = AU$.

The objective follows the economic--emission dispatch model of
Abido~\cite{MAA:03}, which considers a problem of energy dispatch to
minimize fuel costs and pollutant emissions.  Let $m_i=p_i^0+\mu_i$
and $s_i^2=\Sigma_{ii}$.  The exact Gaussian expectation of the fuel
cost and emission models are
\begin{align*}
  \bar F_i(\mu,\Sigma)
    &=a_i+b_im_i+c_i(m_i^2+s_i^2),\\
  \bar E_i(\mu,\Sigma)
    &=10^{-2}\!\left[\alpha_i+\beta_im_i+
      \gamma_i(m_i^2+s_i^2)\right]\\
    &\quad+\zeta_i\exp\!\left(\lambda_i m_i+
      \tfrac12\lambda_i^2s_i^2\right).
\end{align*}
Here, $(a_i,b_i,c_i)$ are the constant, linear, and quadratic
fuel-cost coefficients, which practical represent the fixed operating,
linear production and the curvature cost, respectively. Likewise,
$(\alpha_i,\beta_i,\gamma_i)$ characterize the polynomial component of
pollutant emissions, while $(\zeta_i,\lambda_i)$ determine the
magnitude and sensitivity of the exponential component. The covariance
enters through $\mathbb{E}[P_i^2]=m_i^2+s_i^2$ and
$\mathbb{E}[e^{\lambda_i P_i}] =e^{\lambda_i m_i+\lambda_i^2s_i^2/2}$.
Thus, the expected costs account for both the mean dispatch and its
uncertainty. 
In particular, the exponential emission term makes the objective
smooth, convex, nonlinear, and nonquadratic.  Following the weighted
scalarization in \cite{MAA:03}, we minimize
\begin{equation*}
  \begin{aligned}
    J(\mu,\Sigma)
      &=\frac{w}{n}\sum_{i=1}^n\bar F_i
        +\frac{(1-w)\ell_e}{n}\sum_{i=1}^n\bar E_i,\\
    w&=0.5,\qquad \ell_e=3000.
  \end{aligned}
\end{equation*}
The weight $w$ balances the economic and environmental objectives, while
$\ell_e$ rescales the emission term to a magnitude comparable to the fuel cost.
Thus, $w=0.5$ assigns equal weights after scaling, rather than equating the two
quantities in their original physical units. The normalization by $n$ makes the
objective comparable across different numbers of controllable resources. The six
coefficient sets in Table~I of~\cite{MAA:03} are repeated across the scalable
feeder. For each contiguous feeder region $g$, let $A_g$ collect the
corresponding rows of $A$.  We impose the nonlinear matrix inequality
\begin{equation}
  \label{eq:grid-matrix-constraint}
  H_g(\mu,\Sigma):=A_g\Sigma A_g^\intercal
  +(A_g\mu)(A_g\mu)^\intercal-\Gamma_g\preceq0,
\end{equation}
together with
$\subscr{\sigma}{min}I\preceq\Sigma\preceq\subscr{\sigma}{max}I$.
Constraint \eqref{eq:grid-matrix-constraint} bounds the complete
regional voltage second-moment matrix, including cross-bus
correlations.

\begin{figure}[htbp]
  \centering
  \includegraphics[width=\columnwidth]{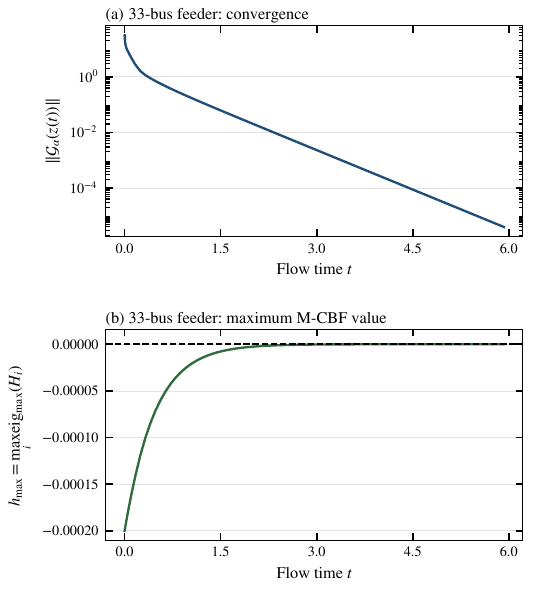}
  \caption{\small Convergence and constraint satisfaction of the MC-SGF for the
  33-bus stochastic economic--emission dispatch problem. (a) The safe-flow norm
  exhibits approximately exponential decay. (b) The maximum constraint
  eigenvalue, $h_{\max}=\max_i\mathrm{eig}_{\max}(H_i(\mu,\Sigma))$, remains
  nonpositive throughout the recorded iterations, confirming numerical
  feasibility of the matrix constraints. The dashed horizontal line indicates
  the feasibility boundary $h_{\max}=0$.}
\label{fig:smart-grid-convergence}
\end{figure}

In the numerical case we have $n=32$ buses, eight $4\times4$ regional
constraints, and two $32\times32$ covariance constraints. It therefore
contains 32 mean variables and 528 independent covariance variables.
We use $(\subscr{\sigma}{min}, \subscr{\sigma}{max}) =
(8\times10^{-4},3\times10^{-2})$ and start from $\mu_0=0$,
$\Sigma_0=10^{-3}I$.  After terminating with an acceptable gap, the
safe-flow norm is $2.72\times10^{-6}$, the objective gap is
$1.98\times10^{-5}$, and the worst constraint eigenvalue is
$-3.58\times10^{-10} < 0$.  
Figure~\ref{fig:smart-grid-convergence} illustrates the numerical convergence of
the MC-SGF for the 33-bus feeder. The safe-flow norm exhibits an approximately
exponential decay, while the maximum constraint eigenvalue remains nonpositive
throughout the recorded iterations, confirming numerical feasibility of the
matrix inequalities.

\section{Conclusion}
We developed safe gradient flows for constrained stochastic optimization in
mean-covariance coordinates. 
By exploiting the Banach-space structure of matrix spaces and matrix control
barrier functions, the proposed framework preserves scalar and semidefinite
constraints along the flow. We established the feasibility of the SGF-QP under
the matrix MFCQ and the local Lipschitz continuity of the flow under constraint
nondegeneracy (CND). Furthermore, CND guarantees local asymptotic stability at
isolated KKT local minimizers, while the additional strict complementarity (SC)
and strong second-order sufficient conditions (SSOSC) ensure local exponential
stability. For Gaussian models, the moment coordinates parameterize the
distribution directly, whereas the framework also accommodates nonparametric
moment-based distributionally robust optimization.
The
numerical examples demonstrate the method on a Gaussian optimization problem
with a nonlinear semidefinite constraint, a distributionally robust swarm
stabilization problem with uncertain disturbances and chance constraints, and a
560-variable stochastic economic--emission dispatch problem on a 33-bus network.
Future work will address ambiguity sets with additional support or tail
information, sample-based moment estimation, and structure-exploiting solvers
for larger matrix-constrained problems.

\appendices
\renewcommand{\thesection}{\Alph{section}}
\renewcommand{\thesectiondis}{\Alph{section}}

\renewcommand{\thelemma}{\Alph{section}.\arabic{lemma}}
\renewcommand{\thefigure}{\Alph{section}.\arabic{figure}}
\renewcommand{\thetable}{\Alph{section}.\Roman{table}}
\renewcommand{\thetheorem}{\Alph{section}.\arabic{theorem}}

\section{Proof of Theorem~\ref{thm:CQ-KKT}}\label{appendix:A}
Before proving Theorem~\ref{thm:CQ-KKT}, which provides a particular
characterization of optimality in terms of the matrix MFCQ, we first
recall the following~\cite{MG:69}.

Consider two arbitrary Banach spaces $\ZZ$ and $\WW$ and a map
$H: \ZZ \to \WW$.  Let $\mathcal{A} \subseteq \ZZ$,
$\mathcal{B} \subseteq \WW$ be two non-empty subsets and define
$\CC = \setdef{z \in \mathcal{A}}{H(z) \in \mathcal{B}} =
H^{-1}(\mathcal{B})\cap \mathcal{A}\neq \emptyset$. We introduce
following definitions, which apply to general $\ZZ$ and $\WW$ and
subsets therein.
\begin{definition}\label{def:pos-neg-cones}\longthmtitle{Positive and Negative Dual Cones}
  Given a subset $\mathcal{D} \subseteq \ZZ$, its
  \textit{positive and negative dual cones} are, respectively,
  \begin{align}
    \mathcal{D}^+ & =
            \setdef{\zeta \in \ZZ^*}{\langle \zeta, v
            \rangle \ge 0, \forall v \in \mathcal{D}},  \notag \\
    \mathcal{D}^- & = \setdef{\zeta \in \ZZ^*}{\langle
            \zeta, v \rangle \le 0, \forall v \in \mathcal{D}}. \tag*{\oprocend}
  \end{align}
\end{definition}

\begin{definition}\longthmtitle{Linearized and Multiplier Cones}
  Consider the objects prior to Definition~\ref{def:pos-neg-cones}. 
Assume that $H$ is Fr{\'e}chet differentiable at
$z \in \CC$.

 The \emph{linearized cone} of $\CC$ at $z$ w.r.t. $H$
is defined as 
  \begin{equation*}
    \linearcone(\mathcal{B}, H(z)) = \setdef{v \in \ZZ}{D H(z) [v] \in
      \pseutancone{\mathcal{B}}{H(z)}}.
  \end{equation*}  
  The corresponding \emph{multiplier cone} is 
  \begin{equation*}
    \multcone(z) = \setdef{\eta \in \ZZ^*}{ \eta = D^* H(z) [\zeta],
    \zeta \in  \pseutancone{\mathcal{B}}{H(z)}^- },
\end{equation*}
where
$D^*H(z)$ denotes the adjoint.\oprocend
\end{definition}

Let $\varPsi: \mathcal{A} \to \real$ be a mapping, and consider
the problem of maximizing $\varPsi$ over
$\mathcal{\CC}$. 
The following result will be used.
\begin{theorem}
  \longthmtitle{Guignard~\cite[Theorem 2]{MG:69}}
  \label{thm:GCQ} 
   Let $\zstar \in \ZZ $ 
  and assume that $\varPsi$ is Fr\'echet differentiable. If
  $\multcone(\zstar)$ is closed, and there exists a closed convex cone
  $\mathcal{G} \subset \ZZ$ such that $\linearcone(\mathcal{B}, H(\zstar)) \cap
  \mathcal{G} = \pseutancone{\mathcal{C}}{\zstar}$, and
  $\linearcone(\mathcal{B}, H(\zstar))^- + \mathcal{G}^-$ is closed, then a
  necessary condition for $\zstar$ to maximize $\varPsi$ over $\mathcal{C}$ is
  that there exist $\zeta \in \pseutancone{\mathcal{B}}{H(z)}^+$ such that
  $\nabla \varPsi(\zstar) + D^* H(\zstar) [\zeta] \in \mathcal{G}^-$.
  Furthermore, if $\varPsi$ is continuous and concave at $\zstar$, $\mathcal{G}$
  satisfies $z - \zstar \in \mathcal{G}$ for all $z \in \mathcal{C}$, and if
  $\mathcal{C}$ is convex or $H^{-1}(\mathcal{B})$ is convex, then the
  condition is also sufficient for $\zstar$ to solve the problem. \oprocend
\end{theorem} 

Now we apply the previous theorem to conclude Theorem~\ref{thm:CQ-KKT}
via the matrix MFCQ. In what follows,
$\ZZ = \real^n \times \symmatrices{n}$ and we take $\WW = \SS $,
$H$, the matrix-valued constraint function of
  problem~\eqref{eq:z-opt}, $\mathcal{B} = \SSnsd$, $\mathcal{A} = \ZZ$, and
$\mathcal{C} = \setdef{z \in \ZZ}{H(z) \in \SSnsd}$. %
Choose $\mathcal{G} = \pseutancone{\ZZ}{\zstar} = \ZZ$, and, thus,
$\mathcal{G}^- = \{ 0 \}$. For our choice of $H$, recall that
$D H(z) [v] = \partial_z H(z) [v]$, for $v \in \ZZ$, while its
adjoint is
$D^* H(z) [\zeta] = \sum_{i=1}^k \nabla H_i(z)^\intercal \zeta_i$, for
$\zeta \in \SS^* \cong \SS$.  The proof relies on the following lemma.
\begin{lemma}\label{lem:MFCQ-ACQ} \longthmtitle{The matrix MFCQ implies the
    equivalence between the linearized and pseudotangent cones} If the
  matrix MFCQ, cf.~Definition~\ref{def:MFCQ}, holds at $\zstar$, then
  $\linearcone(\SSnsd,H(\zstar)) =\pseutancone{\CC}{\zstar}$. %
\end{lemma}
\begin{proof}
  First, we show a relationship between the tangent and pseudotangent
  cones of $\SSnsd$ at
  $H(\zstar)$. From Definition~\ref{def:Tangent-Cone}, it follows that

  {\small
  \begin{equation}
    \label{eq:tan-cone-symnsd-H}
    \tangentcone{\symmatrixnsdf{m_i}}{H_i(\zstar)} =
    \setdef{R \in \symmatrices{m_i}}{
      q^\intercal R q \le 0, \forall q \in 
      \ker(H_i(\zstar))
    }.
  \end{equation}
  }
  Thus, the Cartesian product of these sets gives
  \begin{equation*}
    \tangentcone{\SSnsd}{H(\zstar)}  = \Pi_{i=1}^k \tangentcone{\symmatrixnsdf{m_i}}{H_i(\zstar)}.
  \end{equation*}
  Since each
  $\symmatrixnsdf{m_i}$ is a convex cone,
  $\tangentcone{\symmatrixnsdf{m_i}}{H_i(\zstar)} =
  \pseutancone{\symmatrixnsdf{m_i}}{H_i(\zstar)}$; therefore, we have
  that $\tangentcone{\SSnsd}{H(\zstar)} =
  \pseutancone{\SSnsd}{H(\zstar)}$.
  
  Now we show that, if the matrix MFCQ holds at $\zstar$, then the
  linearized cone $\linearcone(\SSnsd, H(\zstar))$ is a subset of the
  pseudotangent cone $\pseutancone{\CC}{\zstar}$.  Take an arbitrary
  $v \in \linearcone(\SSnsd, H(\zstar))$; that is,
  $D H(\zstar) [v] \in \pseutancone{\SSnsd}{ H(\zstar)}$, iff
  $\partial_z H_i(\zstar) [v] \in
  \tangentcone{\symmatrixnsdf{m_i}}{H_i(\zstar)}$, for
  $i \in \until{k}$.

  By Definition~\ref{def:MFCQ}, the matrix MFCQ condition at $\zstar$,
  then $H_i(\zstar) \preceq 0$, and there is a $d\in \mathcal{Z}$ such
  that, for every $i \in \activeset(\zstar)$ and every nonzero
  $q \in \ker(H_i(\zstar))\setminus \{0\}$, it holds that
  $q^\intercal \bigl(\partial_z H_i(\zstar) [d] \bigr) q <
  0$.  %
  Therefore, from~\eqref{eq:tan-cone-symnsd-H}, $D H(\zstar)[d]$ lies
  in the interior of
  $\pseutancone{\SSnsd}{H(\zstar)} \equiv
  \tangentcone{\SSnsd}{H(\zstar)}$. 
  Set
    $v_\epsilon = v + \epsilon (d - v)$, for $0<\epsilon \le 1$. Since
    $D H(\zstar) [d] \in \interior{\pseutancone{\SSnsd}{H(\zstar)}}$,
    and $\pseutancone{\SSnsd}{H(\zstar)}$ is convex, the convex hull
    of $D H(\zstar) [v]$ and a small neighborhood of $D H(\zstar) [d]$
    lies in $\pseutancone{\SSnsd}{H(\zstar)}$. By linearity of
    $DH (\zstar)$, $DH(\zstar)[v_\epsilon]$ defines the semi-open
    segment of $DH(\zstar)[v]$ and $DH(\zstar)[d]$, for
    $0<\epsilon \le 1$. As this semi-open segment lies in the interior
    of the previous convex hull, it holds
  \begin{equation}\label{eq:int-cone-condition}
    D H(\zstar) [v_\epsilon] \in 
    \interior{ \pseutancone{\SSnsd}{ H(\zstar)} }. 
  \end{equation}
   Recall that $DH(z)[v_\epsilon]$ defines a section or
  directional derivative; and a well defined mapping from $\ZZ$ to the
  tangent space of $\SS$ for fixed $\epsilon$. Since $\zstar \in \CC$,
  from~\eqref{eq:int-cone-condition}, there is continuously
  differentiable integral curve
  $\xi_{\epsilon}: [0,
  \delta_{\epsilon}) \to \mathcal{C}$ such that $H(\xi_{\epsilon}(t))
  \in \SSnsd$ for all $t \in [0, \delta_{\epsilon})$, with
  $\xi_{\epsilon}(0) = \zstar$, $\dot \xi_{\epsilon}(0) = v_\epsilon$.
  Define a sequence $ \epsilon_n \downarrow 0$, take $t_n \in
  [0,\delta_n)$ with $t_n\downarrow 0$, and $z_n =
  \xi_{\epsilon_n}(t_n) \in \mathcal{C}$. Consequently, by
  Definition~\ref{def:Tangent-Cone}, $v_\epsilon \in
  \tangentcone{\CC}{\zstar}$. Since $v_\epsilon \to v$ as $\epsilon
  \downarrow 0$ and the tangent cone is closed, we conclude that $v
  \in \tangentcone{\CC}{\zstar} \subseteq \pseutancone{\CC}{\zstar}$.

  For the reverse inclusion, let $v \in
  \tangentcone{\mathcal{C}}{\zstar}$. By definition there exist $\{z_n\}
  \subseteq \mathcal{C}$ and $\tau_n \downarrow 0$ such that $(z_n -
  \zstar)/\tau_n \to v$. From the Fr{\'e}chet differentiability of $H$ at
  $\zstar$
  \begin{equation*}
    H(z_n) = H(\zstar) + D H(\zstar) [z_n - \zstar] + o(\|z_n - \zstar\|).
  \end{equation*}
  Since $H(z_n), H(\zstar) \in \SSnsd$, dividing by $\tau_n$ and
  taking the limit shows
  $D H(\zstar) [v] \in \tangentcone{\SSnsd}{H(\zstar)} \equiv
  \pseutancone{\SSnsd}{H(\zstar)}$. Thus,
  $v \in \linearcone(\SSnsd, H(\zstar))$, i.e.,
  $\tangentcone{\mathcal{C}}{\zstar} \subseteq \linearcone(\SSnsd,
  H(\zstar))$. Because $\linearcone(\SSnsd, H(\zstar))$ is a closed
  convex cone, taking the closed convex hull preserves the inclusion,
  so
  $\pseutancone{\mathcal{C}}{\zstar} \subseteq \linearcone(\SSnsd,
  H(\zstar))$.

  Combining the two parts we obtain $\linearcone(\SSnsd, H(\zstar)) =
  \pseutancone{\mathcal{C}}{\zstar}$, which completes the proof.
\end{proof}

\emph{Proof of Theorem~\ref{thm:CQ-KKT}: ~} We first verify the multiplier cone
$\multcone(\zstar)$ is closed. Notice that the closedness of
$\pseutancone{\SSnsd}{H(\zstar)}$ and the finite dimensionality of the
underlying spaces do not, by themselves, guarantee that its image under
$DH(\zstar)$ is closed. We therefore use the matrix MFCQ.

Consider a convergent sequence $\eta_n = D^* H(\zstar) [\zeta_n] \to \eta$ with
$\zeta_n \in \pseutancone{\SSnsd}{H(\zstar)}^-$, we aim to conclude that $\eta
\in \multcone(\zstar)$. To do this, we first show that $\{\zeta_n\}$ is bounded.
Define the normalized sequence $\widehat{\zeta}_n =\frac{\zeta_n}{\|\zeta_n\|}$,
which is bounded. Thus, there is a subsequence of $\{\widehat{\zeta}_n\}$ that
converges to some $\widehat{\zeta}\in \pseutancone{\SSnsd}{H(\zstar)}^-$
satisfying $\|\widehat{\zeta}\|=1$.  If $\{\zeta_n\}$ was unbounded, then $ D^*
H(z) [\widehat{\zeta}] = \lim_{n\to\infty} \frac{\eta_n}{\|\zeta_n\|} =0$. By
the matrix MFCQ, there exists $d \in \ZZ$ such that $ D H(\zstar)[d] \in
\operatorname{int} \pseutancone{\SSnsd}{H(\zstar)}$, cf.~see the proof of
Lemma~\ref{lem:MFCQ-ACQ} for details. Since $D^* H(z)[ d]\in\interior{
\pseutancone{\SSnsd}{H(\zstar)}}$ and $\widehat{\zeta}\in
\pseutancone{\SSnsd}{H(\zstar)}^-\setminus\{0\}$, it follows that
$\langle\widehat{\zeta},D^* H(z) [d]\rangle<0.$ However, $
\langle\widehat{\zeta},D H(z)[ d]\rangle = \langle D^* H(z)
[\widehat{\zeta}],d\rangle =0$,  a contradiction. Hence, $\{\zeta_n\}$ must be
bounded, which implies it contains a convergent subsequence; w.l.o.g.~this is
$\zeta_n\to\zeta\in \pseutancone{\SSnsd}{H(\zstar)}^-$, and $ \eta=D^* H(\zstar)
[\zeta]\in\multcone(\zstar)$.%

Recall $\mathcal{G} = \ZZ$ and $\mathcal{G}^- = \{0\}$.
Lemma~\ref{lem:MFCQ-ACQ} implies that
$\linearcone(\SSnsd, H(\zstar)) \cap \mathcal{G} = \linearcone(\SSnsd,
H(\zstar)) = \pseutancone{\mathcal{C}}{ \zstar}$, which is the first
condition of Theorem~\ref{thm:GCQ}. Besides, it is obvious that
$\linearcone(\mathcal{B},H(\zstar))^-$ is closed since all the
inequalities are defined with $\preceq$ or $\succeq$. This implies
that all the conditions of Theorem~\ref{thm:GCQ} are satisfied.

Next, we show that the statement of Theorem~\ref{thm:GCQ} implies the
KKT conditions in Theorem~\ref{thm:CQ-KKT}. Consider the positive dual
cone $\pseutancone{\SSnsd}{ H(\zstar)}^+$, which characterizes
$\zeta \in \pseutancone{\SSnsd}{ H(\zstar)}^+$. By orthogonality, this
is defined as the product of
$\pseutancone{\symmatrixnsdf{m_i}}{ H_i(\zstar)}^+$, for
$i \in \until{k}$. If $H_i(\zstar) \prec 0$, then
$\pseutancone{\symmatrixnsdf{m_i}}{ H_i(\zstar)} = \symmatrices{m_i}$,
and therefore
$\pseutancone{\symmatrixnsdf{m_i}}{ H_i(\zstar)}^+ = \{0\}$. If
$\subscr{\eig}{max}(H_i(\zstar))=0$,
assume that the multiplicity of the zero eigenvalue is $r$, and let
$\{q_1,\ldots,q_r\}$ be an orthonormal basis of
$\ker(H_i(\zstar))$. Since $H_i(\zstar)$ is symmetric, it admits the
eigen-decomposition
\begin{equation*}
  H_i(\zstar) =
  \underbrace{\sum_{j=1}^{r} \eig_j q_j q_j^\intercal}_{=0} + \sum_{j=r+1}^{m_i} \eig_j q_j q_j^\intercal,
\end{equation*}
where $\{q_1,\dots,q_{m_i}\}$ is a complete orthonormal basis of
$\real^{m_i}$, and $\eig_j$ is the $\supscr{j}{th}$ eigenvalue of
$H_i(\zstar)$. Following similar arguments as in the proof of
Lemma~\ref{lem:MFCQ-ACQ}, the pseudotangent cone
$\pseutancone{\symmatrixnsdf{m_i}}{ H_i(\zstar)}$ is given by

{\small
\begin{equation*}
    \pseutancone{\symmatrixnsdf{m_i}}{ H_i(\zstar)}
    =
    \setdef{R \in \symmatrices{m_i}}
    {q^\intercal Rq \leq 0,\ 
    \forall q \in \ker(H_i(\zstar))}.
\end{equation*}
}
Let $Q=[q_1,\ldots,q_r]$, where $\{q_j\}_{j=1}^r$ is an
orthonormal basis of $\ker(H_i(\zstar))$, and define
$
    \mathcal Q_i
    :=
    \setdef{QYQ^\intercal}{Y\in\symmatrices{r}}.
$ 
Then
\begin{equation*}
    \symmatrixnsdf{m_i} \cup \mathcal Q_i^\perp
    \subseteq
    \pseutancone{\symmatrixnsdf{m_i}}{ H_i(\zstar)}.
\end{equation*}
Indeed, the inclusion for $\symmatrixnsdf{m_i}$ follows immediately, whereas
$R\in\mathcal Q_i^\perp$ iff $Q^\intercal RQ=0$. Hence, 
\begin{equation*}
    \pseutancone{\symmatrixnsdf{m_i}}{ H_i(\zstar)}^+
    \subseteq
    (\symmatrixnsdf{m_i} \cup \mathcal Q_i^\perp)^+ \subseteq \symmatrixnsdf{m_i}  \cap (\mathcal{Q}_i^\perp)^+.
\end{equation*}
Consider $\xi \in (\mathcal{Q}_i^\perp)^+$. Then, for any
$\theta \in \mathcal{Q}_i^\perp$, $\langle \xi, \theta \rangle \ge 0$,
and, as $\mathcal{Q}_i^\perp$ is a linear subspace,
$\langle \xi, -\theta \rangle \ge 0$.  The two inequalities must equal
to 0 if $\xi \neq 0$. As a result,
$(\mathcal{Q}_i^\perp)^+ = (\mathcal{Q}_i^\perp)^\perp =
\mathcal{Q}_i$, thus
$\pseutancone{\symmatrixnsdf{m_i}}{ H_i(\zstar)}^+ \subseteq
\symmatrixnsdf{m_i}\cap \mathcal{Q}_i$. Then,
  for every $\zeta_i\in \pseutancone{\symmatrixnsdf{m_i}}{ H_i(\zstar)}^+$,
  there exists $Y\in\symmatrices{r}$ such that $\zeta_i=QYQ^\intercal$. Since
  $Q^\intercal H_i(\zstar)=0$, we obtain $ \langle \zeta_i,H_i(\zstar)\rangle =
  \tr\!\left(QYQ^\intercal H_i(\zstar)\right) =0 $.
Therefore, $ \zeta \in \pseutancone{\SSnsd}{ H(\zstar)}^+$ is
equivalent to $(\Lambda_i) = -(\zeta_i) \in \SS_{\succeq 0} $ such
that the complementary slackness of the KKT conditions holds. Finally,
choose $\varPsi = -J$. Then,$\nabla \varPsi(\zstar) + D^* H(\zstar)
[\zeta] \in \mathcal{G}^- = \{0\}$ is equivalent to $ \nabla J(\zstar)
+ \sum_{i=1}^k \nabla H_i(\zstar)^\intercal \Lambda_i = 0.$
  
For the sufficiency, $J$ is convex and continuous at $\zstar$ implies
$\varPsi$ is continuous and concave at $\zstar$. Since $\mathcal{G} =
\ZZ$ is the whole vector space, the condition $z - \zstar \in
\mathcal{G}$ for all $z \in \ZZ$ is trivially satisfied. Moreover,
$\CC$ is convex since it is defined by convex constraints. Hence, the
conditions of Theorem~\ref{thm:GCQ} are also sufficient for $\zstar$
to maximize $\varPsi$ or, equivalently, to minimize $J$, over $\CC$.
\proofend

\section{Proof of Lemma~\ref{lem:MCBF-MFCQ}}
\label{appendix:B} 
The admissible multiplier set $K_\alpha(z)$ can be written as {\small
\begin{equation*}
  \setdef{\Lambda \in \SS_{\succeq 0}}{- \partial_z H(z) [\nabla H(z)^\intercal \Lambda]
    \preceq \partial_z [H(\nabla J(z))] - \alpha H(z)}.
\end{equation*}
} 

The aim of this proof is to show that the above inequality is strictly
feasible under the matrix MFCQ; that is

{\small
\begin{equation}\label{eq:primal_farkas}
  \exists \Lambda \succeq 0, \; -\partial_z H(z)
  [\nabla H(z)^\intercal \Lambda] \prec \partial_z H[\nabla J(z)] - \alpha H(z).
\end{equation}
}

To this end, we introduce the generalized Farkas' Lemma after some
preliminary definitions.
\begin{definition}[Dual Pair~\cite{BDC-JJK:77}] 
  Let $\mathcal{X}^\sharp$ be the set of all linear functionals on
  $\mathcal{X}$, and $\mathcal{X}^*$  the subspace of $\mathcal{X}^\sharp$
  consisting all linear functionals that are continuous. The pair
  $( \mathcal{X}, \mathcal{X}^* )$ is called a \emph{dual pair} if the bilinear form
  $\langle \cdot, \cdot \rangle: \mathcal{X} \times \mathcal{X}^* \to \real$ is
  \emph{non-degenerate}; that is, for every nonzero $x \in \mathcal{X}$, there
  is $\zeta \in \mathcal{X}^*$ such that
  $\langle x, \zeta \rangle \neq 0$, and for every nonzero
  $\zeta \in \mathcal{X}^*$, there is $x \in \mathcal{X}$ such that
  $\langle x, \zeta \rangle \neq 0$.  \oprocend
\end{definition}

\begin{definition}[Weak Topologies]
  The \emph{weak topology} of a dual pair $(\mathcal{X},\mathcal{X}^*)$, denoted by
  $\sigma(\mathcal{X},\mathcal{X}^*)$, is the coarsest topology on $\mathcal{X}$ that makes
  $\langle \cdot, \zeta \rangle$ is continuous for every
  $\zeta\in\mathcal{X}^*$. Equivalently, a sequence $\{x_\ell\}\subset\mathcal{X}$
  converges weakly to $x$ if
  $\langle x_\ell,\zeta\rangle\to\langle x,\zeta\rangle$ for every
  $\zeta\in\mathcal{X}^*$. A set is \emph{weakly closed} if it is closed with
  respect to the weak topology. A linear map $A:\mathcal{X}\to\WW$ is
  \emph{weakly continuous} if it is continuous when both spaces are
  equipped with their weak topologies. In finite-dimensional normed
  spaces, the weak and norm topologies coincide. \oprocend
\end{definition}

\begin{theorem}
  \longthmtitle{Generalized Farkas' Lemma~{\cite[Theorem
  2]{BDC-JJK:77}}}
  \label{thm:Farkas} 
  Let $( \mathcal{X}, \mathcal{X}^* )$, $( \WW, \WW^* )$ be dual
  pairs.  Let $\mathcal{J}$ be a convex cone in $\mathcal{X}$ and $A:
  \mathcal{X} \to \WW$ be a weakly continuous linear map. Then,the
  following are equivalent conditions on $v \in \WW$:
  \begin{enumerate}
  \item The equation $A x = v$ has a solution $x \in \mathcal{J}$; 
  \item Any $w^*$ s.t. $A^* w^* \in \mathcal{J}^+$ implies
    $\langle v, w^* \rangle \ge 0$.   \oprocend
  \end{enumerate}
\end{theorem}

\emph{Proof of Lemma~\ref{lem:MCBF-MFCQ}:~}We will apply the previous
generalized Farkas' Lemma twice to prove Lemma~\ref{lem:MCBF-MFCQ}.
Since all spaces considered here are finite dimensional, their weak
and norm topologies coincide. In our case, $\mathcal{X} = \SS
\times \SS$ 
and $\WW = \SS$, equipped with the standard block-wise trace
inner-product. %
With $H: \ZZ
\to \SS$ given above, we define $H^\epsilon(z) = H(z) +
\frac{\epsilon}{\alpha}I$, for $\epsilon > 0$, and $I = (I_{m_1},
\ldots, I_{m_k})$ composed of identity matrices of various
dimensions.  We also take the closed convex cone $\mathcal{J}
=\SSpsd\times\SSpsd \subseteq \mathcal{X}$. 

The equivalent system to~\eqref{eq:mcbf}
(or~\eqref{eq:primal_farkas}) is described by a system 1) in
Theorem~\ref{thm:Farkas}. %
To see this, construct $Ax = v$ %
with $\Lambda$ and $\Gamma \succeq 0$ such that
\begin{equation*}
  -\partial_z H(z) [\nabla H(z)^\intercal \Lambda] +
  \Gamma = \partial_z H(z) [\nabla J(z)] - \alpha H^\epsilon(z).
\end{equation*}
Therefore, $A(\Lambda, \Gamma) = -\partial_zH(z)[\nabla
H(z)^\intercal\Lambda]+\Gamma$, which is a (weakly) continuous linear
map of $(\Lambda, \Gamma)$, and $v = \partial_z H(z) [\nabla J(z)] -
\alpha
H^\epsilon(z)$. Observe that this equation has a solution in
$(\Lambda, \Gamma)\in \mathcal{J}$ for some $\epsilon
>0$ iff~\eqref{eq:primal_farkas} has a solution.
Next, we  construct the dual system 2) in Theorem~\ref{thm:Farkas}, which
requires the adjoint of $A$. Take $\xi \in \SS^* = \SS$, we have $ \langle
A(\Lambda, \Gamma) , \xi \rangle_\SS = \langle (\Lambda, \Gamma), A^* \xi
\rangle_{\mathcal{X}}.  $
Based on this, we have
\begin{align*}
  \langle A(\Lambda, \Gamma), \xi \rangle_\SS
  & = \langle -\partial_z H(z)[ \nabla H(z)^\intercal \xi], \Lambda \rangle_\SS
    + \langle \Gamma, \xi \rangle_\SS, \\
  A^* \xi & = \left( -\partial_z H(z)[\nabla H(z)^\intercal \xi], 
                     \; \xi 
              \right).
\end{align*}
Thus, 2) in Theorem~\ref{thm:Farkas} translates into the
following. Any $w^*$ s.t.~$A^* w^* \in \mathcal{J}^+$, means
\begin{equation}
  \label{eq:farkas-dual-1}
  -\partial_z H(z) [\nabla H(z)^\intercal \xi] 
  \succeq 0, \qquad
  \xi 
  \succeq 0,
\end{equation}
for $\xi \in \SS$. This implies  $\langle v, w^* \rangle \ge
0$, which means
\begin{equation}
  \label{eq:farkas-dual-2}
  \langle 
    \partial_z H(z) [\nabla J(z)] - \alpha H^\epsilon(z), \xi 
  \rangle_\SS \ge 0.
\end{equation}
Consider~\eqref{eq:farkas-dual-1}. 
Since both
$-\partial_zH(z)[\nabla H(z)^\intercal\xi]\succeq0$
and $\xi\succeq0$, we have
\begin{align*}
  0
  \le
  \langle
    -\partial_z H(z)[\nabla H(z)^\intercal\xi],
    \xi
  \rangle_{\SS}
  &=
  -\langle
    \nabla H(z)^\intercal\xi,
    \nabla H(z)^\intercal\xi
  \rangle_{\ZZ} \\
  &=
  -\|\nabla H(z)^\intercal\xi\|_{\ZZ}^2
  \le 0,
\end{align*}
which implies
$
  \nabla H(z)^\intercal\xi =0,
$
and~\eqref{eq:farkas-dual-2} reduces to
\begin{equation}\label{eq:second-farkas}
  \langle
    -\alpha H^\epsilon(z),\xi
  \rangle_{\SS}
  =
  \langle
    -\alpha H(z)-\epsilon I,\xi
  \rangle_{\SS}
  \ge 0.
\end{equation}
To sum up,~\eqref{eq:primal_farkas}, which holds iff
$A(\Lambda,\Gamma) = v$ for some
$\epsilon$, is equivalent to~\eqref{eq:farkas-dual-2}
implying~\eqref{eq:second-farkas}, from a first application of Farkas'
lemma.

We now apply Theorem~\ref{thm:Farkas} a second time to
establish~\eqref{eq:second-farkas} in terms of the matrix MFCQ. Take as primal
space $\widehat{\ZZ} = \ZZ\times\SS$ and define the convex cone
$\widehat{\mathcal{J}} := \ZZ\times\SSpsd$. Since $\ZZ$ is the whole
vector space, its positive dual cone is $\ZZ^+=\{0\}$, while $\SSpsd$ is
self-dual. Hence, $\widehat{\mathcal{J}}^+ = \{0\}\times\SSpsd$. Define
the linear map $\widehat A(\chi,\Gamma) := \partial_zH(z)[\chi]+\Gamma $ for
$(\chi,\Gamma)\in\ZZ\times\SS$, and let $\widehat v := -\alpha H^\epsilon(z) =
-\alpha H(z)-\epsilon I$. Condition 1) of Theorem~\ref{thm:Farkas} requires the
existence of a solution $(\chi,\Gamma)\in\widehat{\mathcal{J}}$ such that
$\widehat A(\chi,\Gamma)=\widehat v$; that is, $\partial_zH(z)[\chi]+\Gamma =
-\alpha H(z)-\epsilon I$ and $ \Gamma\succeq0$. Equivalently,
\begin{equation}\label{eq:final-farkas}
  \partial_zH(z)[\chi]
  \preceq
  -\alpha H(z)-\epsilon I = -\alpha H^\epsilon(z).
\end{equation}

Next, we construct the dual condition. For any $\xi\in\SS$ we have $
\langle \widehat A(\chi,\Gamma),\xi \rangle_{\SS}= \langle \chi,\nabla
H(z)^\intercal \xi \rangle_{\ZZ} + \langle \Gamma,\xi \rangle_{\SS}.$
Therefore, $ \widehat A^*\xi = ( \nabla H(z)^\intercal \xi,\xi) $. The condition
$\widehat A^*\xi\in\widehat{\mathcal{J}}^+$ is thus equivalent to $ \nabla
H(z)^\intercal\xi=0$ and $ \xi\succeq0$. Consequently, 2) in
Theorem~\ref{thm:Farkas} boils down to
\begin{equation*}
  \nabla H(z)^\intercal\xi=0,\quad \xi\succeq0
  \quad\Longrightarrow\quad
  \langle
    -\alpha H^\epsilon(z),\xi
  \rangle_{\SS}
  \ge0,
\end{equation*}
which is exactly~\eqref{eq:second-farkas}. Therefore, if we prove that
there exist $\chi \in \ZZ$ satisfying~\eqref{eq:final-farkas}, then
the inequality~\eqref{eq:primal_farkas} is feasible by
applying Theorem~\ref{thm:Farkas} twice.

Now recall the condition of Lemma~\ref{lem:MCBF-MFCQ}, which states that the
MFCQ (cf. Definition~\ref{def:MFCQ}) holds at $z$. We want to show that there
exists a direction $\chi \in \ZZ$ and a scalar $\epsilon > 0$ such that $
\partial_z H_i(z)[\chi] \preceq -\alpha H_i(z) - \epsilon I_{m_i} $, for all $i
\in \until{k}$. Let $d \in \ZZ$ be the strict feasibility direction guaranteed
by the MFCQ. We will construct our direction as a scaled version of this vector,
$\chi = \gamma d$, for a sufficiently small $\gamma > 0$. We consider two cases:

\emph{Case 1 (Inactive Constraints, $i \notin \activeset(z)$):} For $i \notin \activeset(z)$,
$H_i(z)\prec0$, and; hence, $-\alpha H_i(z)\succ0$. Since $\partial_zH_i(z)[d]$
is a fixed symmetric matrix, there is $\gamma_i>0$ such that, for every
$0<\gamma<\gamma_i$ it holds $\gamma\partial_zH_i(z)[d]+\alpha H_i(z)\prec0$.

\emph{Case 2 (Active Constraints, $i \in \activeset(z)$):} If $i \in \activeset(z)$,
$\subscr{\eig}{max}(H_i(z))=0$. The MFCQ guarantees that, for every nonzero
$p\in\ker(H_i(z))$, there is $ p^\intercal (\partial_z H_i(z) [d]) p < 0$.
Because $H_i(z) \preceq 0$ and the quadratic form of $\partial_z H_i(z)[d]$ is
strictly negative on the subspace where $p^\intercal H_i(z) p = 0$, there exists
a sufficiently large constant $\beta_i > 0$ such that $ \partial_z H_i(z)[d] +
\beta_i H_i(z) \prec 0$.

To match the form of our target inequality, we select $\gamma_i =
\frac{\alpha}{\beta_i} > 0$. Multiplying the above strict inequality by
$\gamma_i$ yields $\gamma_i \partial_z H_i(z)[d] + \alpha H_i(z) \prec 0$.

Since there are finitely many constraints, we can select a single
$\gamma > 0$ that satisfies both cases by choosing $\gamma < \min_{i
\notin \activeset(z)} \gamma_i$ and $\gamma \le \min_{i \in
\activeset(z)} \frac{\alpha}{\beta_i}$. Setting $\chi = \gamma d$, we
ensure that the matrix $\partial_z H_i(z)\chi + \alpha H_i(z)$ is
strictly negative definite for all $i \in \until{k}$. By the
definition of strict negative definiteness, we can bound this away
from zero by some minimal eigenvalue margin $\epsilon > 0$. Therefore,
we have $\partial_z H_i(z)[\chi] \preceq -\alpha H_i(z) - \epsilon
I_{m_i}$, which implies the feasibility of~\eqref{eq:final-farkas}. As
a consequence,~\eqref{eq:primal_farkas} holds and the original
system~\eqref{eq:mcbf} is strictly feasible. \proofend

\section{Proof of Proposition~\ref{prop:eq-of2SGF}}\label{appendix:C}

\emph{Proof of Proposition~\ref{prop:eq-of2SGF}:}
Fix $z\in\ZZ$. In addition to the Lagrangian $L$ of~\eqref{eq:z-opt},
we denote the Lagrangians of~\eqref{eq:SGF-2}
and~\eqref{eq:SGF-1}, respectively, by
{\small
\begin{align*}
  \ell(\Xi,\Lambda;z)
  &:=\tfrac12\|\Xi+\nabla J(z)\|_\ZZ^2 + \big\langle\Lambda,
    \partial_zH(z)[\Xi]+\alpha H(z)\big\rangle_\SS,
  \\
  \widetilde\ell(\Psi,\Gamma,\Omega;z)
  &:=\tfrac12\Big\|
    \nabla H(z)^\intercal\Psi_i\Big\|_\ZZ^2 -\langle\Omega,\Psi\rangle_\SS \\
  &\hspace{-4em}+\big\langle\Gamma,
    -\partial_zH(z)[\nabla J(z)] - \partial_z H(z)
    [\nabla H(z)^\intercal\Psi] +\alpha H(z)\big\rangle_\SS,
\end{align*}
}where $\Lambda,\Gamma,\Omega\succeq0$; $\Gamma$ and $\Omega$ are the
multipliers for the barrier inequalities and $\Psi\succeq0$
  in~\eqref{eq:SGF-1}, 
respectively.

We check first the first two conditions of the proposition.  Let
$(\Xi,\Lambda)$ satisfy the KKT conditions
of~\eqref{eq:SGF-2}. Stationarity of $\ell$ gives
$\Xi=-\nabla J(z)-\sum_{i=1}^k\nabla H_i(z)^\intercal\Lambda_i$.
Thus, $\Psi=\Lambda$ satisfies the constraints of~\eqref{eq:SGF-1},
and its barrier complementarity conditions coincide with those
of~\eqref{eq:SGF-2}. The stationarity condition for $\widetilde\ell$
is also satisfied by $(\Psi,\Gamma,\Omega)=(\Lambda,\Lambda,0)$, since
the gradients of the quadratic objective and barrier terms with
respect to $\Psi$ cancel. Hence this triple satisfies the KKT
conditions of~\eqref{eq:SGF-1}, showing 1).

Suppose that $\Lambda$ solves~\eqref{eq:SGF-1}.  If $\Psi$ is another
optimizer, the convexity of $K_\alpha(z)$ and strict convexity of the
squared norm of the induced correction imply
$ \sum_{i=1}^k\nabla H_i(z)^\intercal\Psi_i =\sum_{i=1}^k\nabla
H_i(z)^\intercal\Lambda_i.  $ Consequently, every optimizer
of~\eqref{eq:SGF-1} induces the unique velocity
$\Xi=\mathcal G_\alpha(z)$ of~\eqref{eq:SGF-2}, proving~2).

Finally, suppose $z\in\mathcal C$ and the matrix MFCQ holds.  By
Proposition~\ref{prop:SGF2-feasibility}, problem~\eqref{eq:SGF-2}
satisfies its constraint strictly,
so %
its minimizer admits KKT multipliers.  At $\Xi=0$, the KKT conditions
of~\eqref{eq:SGF-2} can be reduced to $\nabla_{\Xi}\ell(\Xi,\Lambda; z)_{|\Xi =
0} = \nabla_zL(z,\Lambda)=0$, $H(z)\preceq0$, $\Lambda\succeq0$, and
$\langle\Lambda,H(z)\rangle_{\mathcal S}=0$, since $\alpha>0$.  These are
precisely the KKT conditions of~\eqref{eq:z-opt}.   Conversely, any KKT pair
of~\eqref{eq:z-opt} satisfies the KKT conditions of~\eqref{eq:SGF-2} at $\Xi=0$,
which is therefore its unique minimizer; which addresses 4). Thus, $\mathcal
G_\alpha(z)=0$ if and only if $z$ is a KKT point of~\eqref{eq:z-opt}. Every
multiplier of \eqref{eq:z-opt} at $z$ is then also a multiplier of
\eqref{eq:SGF-2} at $\Xi=0$, and solves~\eqref{eq:SGF-1} by the first part. This
shows 3). \proofend

\section{Proof of Proposition~\ref{prop:CND-MFCQ}}
\label{appendix:D}
\emph{Proof of Proposition~\ref{prop:CND-MFCQ}:} ~
Fix $z\in\CC$ satisfying the CND. Since $H_i(z)\preceq0$, we have
  $r_i^+(z)=0$. Recall the calculation of the tangent cone
  $\tangentcone{\symmatrixnsdf{m_i}}{H_i(z)}$
  as~\eqref{eq:tan-cone-symnsd-H} from Appendix~\ref{appendix:A}. It
  can be seen that the largest linear space inside it is

  {\small
  \begin{equation*}
    \linearspace\big(
    \tangentcone{\symmatrixnsdf{m_i}}{H_i(z)}
    \big)
    =\setdef{W_i\in\symmatrices{m_i}}{
    (U_i^0(z))^\intercal W_iU_i^0(z)=0}.
\end{equation*}
}
  Thus, the CND is equivalent to the surjectivity of the mapping
  $d\mapsto\bigl((U_i^0(z))^\intercal
  \partial_zH_i(z)[d]U_i^0(z)\bigr)_{i=1}^k$ onto
  $\prod_{i=1}^k\symmatrices{r_i^0(z)}$.  Consequently, if the CND holds,
  there exists $d\in\ZZ$ such that
  $(U_i^0(z))^\intercal\partial_zH_i(z)[d]U_i^0(z)
  =-I_{r_i^0(z)}\prec0$ for every $i$ with $r_i^0(z)>0$. This proves
  the matrix MFCQ at~$z$.

  We next establish the matrix EMFCQ at nearby points, including
  the infeasible ones. Suppose that $i$ is such that $r_i^0(z)=0$. Then,
  since $z \in \mathcal{C}$, $H_i(z)\prec0$, and continuity ensures
  $H_i(\tilde z)\prec0$ locally. Thus,
    $i \notin \mathcal{I}_{\ge 0} (\tilde z)$ in a neighborhood of
    $z$, and
  we do not need to check the EMFCQ for~$i$.

  For each remaining $i$ such that $r_i^-(z)>0$, choose
  $\gamma_i>0$ such that $ H_i(z)\preceq -\gamma_i\Pi_{\mathcal
  H_i^-(z)}.  $
  For any nearby $\tilde z$ and $p\in\mathcal H_{i}^{\ge0}(\tilde z)$,
  write $p=p_0+p_-$, where $p_0=\Pi_{\mathcal H_i^0(z)}p$ and $p_-=\Pi_{\mathcal
    H_i^-(z)}p$. Since $p^\intercal H_i(\tilde z)p\geq0$,
  we
  obtain,
  $
    0
    \leq p^\intercal H_i(\tilde z)p
    \leq-\gamma_i\|p_-\|^2
    +\|H_i(\tilde z)-H_i(z)\|_2\|p\|^2.
  $
  Consequently, $\|p_-\|\leq\eta_i(\tilde z)\|p\|$, where
  $
    \eta_i(\tilde z):=
    \sqrt{\|H_i(\tilde z)-H_i(z)\|_2/
    {\gamma_i}}.
  $
  If $r_i^-(z)=0$, then $p_-=0$ and we simply set $\eta_i(\tilde
  z)=0$. In either case, $\eta_i(\tilde z)\to0$ as $\tilde z\to z$.

  For each $p_0$, due to the CND, we can then take the previous $d$
  such that 
  $
    p_0^\intercal\partial_zH_i(z)[d]p_0
    =-\|p_0\|^2.
  $
  Recalling that $p=p_0+p_-$, we have
  \begin{align*}
    &p^\intercal\partial_zH_i(z)[d]p\\
    &\leq-\|p\|^2+
    \|\partial_zH_i(z)[d]+I_{m_i}\|_2
    (2\eta_i(\tilde z)+\eta_i(\tilde z)^2)\|p\|^2,
  \end{align*}
  where we have added and subtracted $I_{m_i}$ and used the
  inequalities above. 
  Therefore,
  \begin{align*}
    &p^\intercal\partial_zH_i(\tilde z)[d]p \leq\Big(
      \|\partial_zH_i(\tilde z)[d]
      -\partial_zH_i(z)[d]\|_2 \\
    & {} -1+\|\partial_zH_i(z)[d]+I_{m_i}\|_2
    (2\eta_i(\tilde z)+\eta_i(\tilde z)^2)
    \Big)\|p\|^2.
  \end{align*}
  By continuity of $H_i$ and $\partial_zH_i$, the coefficient on the
  right-hand side converges to $-1$ as $\tilde z\to z$. Since the number of
  constraints is finite, there exists a common neighborhood $\mathcal
  N_z$ such that
  $
    p^\intercal\partial_zH_i(\tilde z)[d]p
    \leq-\tfrac12\|p\|^2
  $
  for every $i$, $\tilde z\in\mathcal N_z$, and $p\in\mathcal H_{i}^{\ge0}(\tilde
  z)$. Hence, the same direction $d$ satisfies the matrix EMFCQ throughout
  $\mathcal N_z$.
  \proofend

\bibliographystyle{IEEEtran}
\bibliography{ref}

\end{document}